\documentclass[11pt]{amsart}

\usepackage{amsmath}
\usepackage{amssymb}
\usepackage{amsthm} 
\usepackage[pagebackref]{hyperref}
\usepackage{bbm}
\usepackage{pdfsync}
\usepackage{esint} %integrals
\usepackage[utf8]{inputenc}
\usepackage[utf8]{inputenc}
\usepackage[T1]{fontenc}

\hypersetup{
	colorlinks=true, % make hyperlinks different color
	linkcolor=blue,  % color of \ref
	citecolor=blue, % color of \cite
}
\usepackage{enumerate} 
\usepackage[shortlabels]{enumitem}
\usepackage{mathtools}
\usepackage{comment} 
\usepackage[english]{babel}
\usepackage[dvipsnames]{xcolor}

\usepackage[a4paper, margin={3cm}]{geometry}

\newcommand{\R}{{\mathbb R}}       % Field of real numbers
\newcommand{\N}{{\mathbb N}}

\newcommand{\DD}{{\mathcal D}}

\newcommand{\HH}{{\mathcal H}}

\newcommand{\cA}{{\mathcal A}}

\newcommand{\TT}{{\mathcal T}}

\newcommand{\cM}{{\mathcal M}}

\newcommand{\cS}{{\mathcal S}}
\newcommand{\cG}{{\mathcal G}}
\newcommand{\cB}{{\mathcal B}}

\newcommand{\ds}{\displaystyle }

\newcommand{\rf}[1]{{(\ref{#1})}}

\newcommand{\supp}{\operatorname{supp}}

\newcommand{\vphi}{{\varphi}}
\newcommand{\ve}{{\varepsilon}}
\newcommand{\vv}{{\vspace{2mm}}}

\newcommand{\wt}[1]{{\widetilde{#1}}}

\newcommand{\pom}{{\partial\Omega}}

\newcommand{\Nice}{{\mathsf{Nice}}}
\newcommand{\Ug}{{\mathsf{Ugly}}}

\newcommand{\ra}{\rightarrow}

\newcommand{\HD}{\mathcal{H}}

\newcommand{\abs}[1]{\left \lvert #1 \right \rvert}

\DeclareMathOperator{\divv}{\mathrm{div}}

\DeclareMathOperator{\dist}{\mathrm{dist}}
\renewcommand{\epsilon}{\varepsilon}

\def\XXint#1#2#3{{\setbox0=\hbox{$#1{#2#3}{\int}$ }
\vcenter{\hbox{$#2#3$ }}\kern-.58\wd0}}

\def\H11{\textup{H}^1_1} 					%BMO

\usepackage{pgf,tikz} %tikz: dibuixos i esquemes, com el cercle

\definecolor{ffffff}{rgb}{1.0,1.0,1.0}
\definecolor{qqqqff}{rgb}{0.0,0.0,1.0}
\definecolor{ffqqqq}{rgb}{1.0,0.0,0.0}
\definecolor{zzzzqq}{rgb}{0.6,0.6,0.0}
\definecolor{marronet}{rgb}{0.6,0.2,0}
\definecolor{negre}{rgb}{0,0,0}
\definecolor{vermell}{rgb}{0.8,0.05,0.05}
\definecolor{blau}{rgb}{0.3,0.2,1.}
\definecolor{blauclar}{rgb}{0.,0.,1.}
\definecolor{grisfosc}{rgb}{0.25098039215686274,0.25098039215686274,0.25098039215686274}
\definecolor{verd}{rgb}{0.1,0.6,0.1}
\definecolor{taronja}{rgb}{0.9,0.6,0.05}
\definecolor{vermellclar}{rgb}{1.,0.,0.}
\definecolor{verdet}{rgb}{0,0.8,0.1}
\definecolor{blauverd}{rgb}{0,0.4,0.2}
\definecolor{grisclar}{rgb}{0.6274509803921569,0.6274509803921569,0.6274509803921569}

\newtheorem{theorem}{Theorem}[section]
\newtheorem{lemma}[theorem]{Lemma}
\newtheorem{mlemma}[theorem]{Main Lemma}

\newtheorem{coro}[theorem]{Corollary}

\newtheorem*{claim*}{Claim}

\newtheorem*{theorem*}{Theorem}

\theoremstyle{definition}

\newtheorem{defn}[theorem]{\bf Definition}

\theoremstyle{remark}
\newtheorem{rem}[theorem]{\bf Remark}

\numberwithin{equation}{section}

\newcommand{\brem}{\begin{rem}}
\newcommand{\erem}{\end{rem}}

\begin{document}

\title[Singular set in $C^1$ domains]{Boundary singular set for harmonic functions \\ in $C^1$ domains}
\author{Cole Jeznach and Xavier Tolsa}
\thanks{C. Jeznach was supported by MICIU (Spain) under the grant PID2024-160507NB-I00, and NSF-DMS-2503326}
\address{Departament de Matem\`{a}tiques, Universitat Aut\`{o}noma de Barcelona, Bellaterra, 08193, Spain}
\email{colejeffrey.jeznach@uab.cat}

\address{ICREA, Universitat Aut\`{o}noma de Barcelona, and CRM. Bellaterra, 08193, Catalonia}
\email{xavier.tolsa@uab.cat} 

\date{\today}
\addtocontents{toc}{\protect\setcounter{tocdepth}{1}}

\begin{abstract}
	In this article, we study the boundary behavior of harmonic functions $u \in C(\overline{\Omega})$ where $\Omega$ is a $C^1$ domain. In particular, if $\Sigma \subset \partial \Omega$ is relatively open and $u \not \equiv 0$ vanishes continuously on $\Sigma$, then we show that the singular set of $u$ inside $\Sigma$ has Hausdorff dimension at most $(n-2)$. Here, $x \in \Sigma$ is a singular point if $u$ vanishes to infinite order at $x$, or if $\lim_{r \ra 0} N(x,r) \ge 2$, where $N(x,r)$ is the Kukavica--Nystr\"{o}m frequency function. One of the key tools is a new boundary simplex lemma, which we use to show that for each compact $K \subset \Sigma$, the set of points $x \in K$ where $u$ vanishes to infinite order has Minkowski dimension at most $(n-2)$.
\end{abstract}

\maketitle
\tableofcontents

\section{Introduction}

Suppose that $\Omega \subset \R^n$ is a sufficiently smooth domain, and $u \in C(\overline{\Omega})$ harmonic in $\Omega$. In the upper half space, Bourgain and Wolff \cite{BW90} proved that if $n \ge 3$, there exist non-trival harmonic functions $u \in C^{1,\alpha}(\overline{\Omega})$ for which $u$ and $\partial_\nu u$ can vanish simultaneously on a subset $F \subset \partial \Omega$ of positive surface measure. This was later extended to $C^{1,\alpha}$ domains by Wang \cite{Wang} and to $C^\infty(\overline\Omega)$ functions by Qin and Zhan \cite{QZ26-preprint}. In some sense, these examples show a failure of boundary unique continuation for harmonic functions (and their gradients) on boundary subsets of positive surface measure: there exist two \emph{distinct} $u \ne v$ harmonic in $\Omega$ which share the same Dirichlet and Neumann data on $F \subset \partial \Omega$ with $\HD^{n-1}(F) > 0$. Hence, a harmonic function $u$ cannot be uniquely continued just from knowledge of its Dirichlet and Neumann data on such $F \subset \partial \Omega$.

The story is much different if one assumes that such a harmonic function $u$ has locally zero Dirichlet data. Indeed, suppose in addition that $\Sigma \subset \partial \Omega$ is relatively open, and $u$ vanishes continuously on $\Sigma$. Then in this case, 
by works of Adolfsson, Escauriaza, and Kenig, no non-trivial solution $u$ can vanish to infinite order at any boundary point $x \in \Sigma$ if $\partial \Omega$ is convex \cite{AEK95} or $C^{1,\mathrm{Dini}}$ \cite{AE}, and in either case, the Hausdorff dimension of the \emph{boundary critical set} defined by
\begin{align*}
	\mathcal{C}(u) \coloneqq \{ x \in \Sigma : \abs{\partial_\nu u(x)} = \abs{\nabla u(x)} = 0 \},
\end{align*}
is at most $(n-2)$. More recently, inspired by the quantitative stratification results of Cheeger--Naber--Valtorta \cite{CNV, Naber-Valtorta}, McCurdy and Kenig--Zhao obtained more quantitative information in these respective scenarios. Indeed, if $\partial \Omega$ is convex, then $\mathcal{C}(u) \cap K $ has Minkowski dimension at most $(n-2)$ for all compact $K \subset \Sigma$ \cite{Mccurdy23}. If $\partial \Omega$ is $C^{1,\mathrm{Dini}}$, then  $\mathcal{C}(u) \cap K$ is $(n-2)$-rectifiable and satisfies (finite) Minkowski estimates \cite{KZ22}. In particular, $\HD^{n-2}(\mathcal{C}(u) \cap K) < \infty$ for all compact $K \subset \Sigma$, but such an analogous property may fail for any $C^1$ domain $\Omega$ whose boundary is not $C^{1,\mathrm{Dini}}$ \cite{KZ23}. 

When $\partial \Omega$ is less regular, certain boundary unique continuation principles may still hold, but the conclusions on $\mathcal{C}(u)$ are necessarily weaker. Indeed, the second author proved that if $\partial \Omega$ is the graph of a Lipschitz function with sufficiently small Lipschitz constant, then $\mathcal{C}(u)$ has zero surface measure whenever $u$ is non-zero \cite{Tolsa-CPAM}. This conclusion is the ``right'' one, since in such a domain $\partial_\nu u$ is an integrable function on $\partial \Omega$ and thus is (only) defined almost everywhere with respect to the boundary surface measure, $\sigma = \HD^{n-1}|_{\partial \Omega}$. The corresponding result for large-constant Lipschitz graphs remains open, but related ideas to those in \cite{Tolsa-CPAM} have also been used to prove sharp nodal set estimates for eigenfunctions by Logunov, Malinnikova, Nadirashvili and Nazarov \cite{LMNN} and boundary propagation of smallness for harmonic functions by Cai, the first author, Pacati and Puliatti \cite{CJPP} in $C^1$ domains $\Omega$.

Gallegos extended the result in \cite{Tolsa-CPAM} to solutions to elliptic PDEs with Lipschitz leading coefficients. Beyond this, he showed that for a different notion of the ``boundary critical set,'' $\mathcal{S}(u)$, instead defined by
\begin{align*}
	\mathcal{S}(u) \coloneqq \{ x \in \Sigma \; : \; u \text{ changes sign in every neighborhood of } x\},
\end{align*}
one has that $\dim_M(\mathcal{S}(u) \cap K) \le (n-1-c_n)$ for some small dimensional constant $c_n \in (0,1)$, where $\dim_M$ denotes the Minkowski dimension \cite{Gallegos}. Here the set $\mathcal{S}(u)$ does not necessarily coincide with $\mathcal{C}(u)$, and so instead we will henceforth call $\mathcal{S}(u)$ the \emph{singular set} of $u$. An important consequence of the arguments in \cite{Gallegos} is that 
\begin{align*}
	\mathcal{S}_\infty(u) \coloneqq \{x \in \Sigma : u \text{ vanishes to infinite order at } x \} \subset  \mathcal{S}(u),
\end{align*}
and so $\dim_M(\mathcal{S}_\infty(u) \cap K ) \le (n-1-c_n)$ as well. While the results there hold for Lipschitz domains $\Omega$ with small enough Lipschitz constant, the estimate $(n-1-c_n)$ does not improve as the Lipschitz constant shrinks to zero. In this paper, we develop new tools to show that indeed the ``right'' dimension of $\mathcal{S}(u)$ and $\mathcal{S}_\infty(u)$ in $C^1$ domains is $(n-2)$, as in the case for the set $\mathcal{C}(u)$ when $\partial \Omega$ is $C^{1,\mathrm{Dini}}$. To state our results, we first need to introduce some notation.

\subsection*{Statement of the main results}

In the whole paper we consider a $C^1$ domain $\Omega\subset\R^n$ and a function $u:\overline{\Omega}\to\R$ which is
harmonic in $\Omega$ and continuous in $\overline{\Omega}$. We assume that $u$ vanishes identically on a relatively open
subset $\Sigma\subset\pom$, and extend $u$ by $0$ in $\Omega^c$, so that it is locally continuous across $\Sigma$.

For $r>0$, we denote 
$$H(x,r) = \int_{B(x,r)\cap\Omega} u^2\,dm,\qquad I(x,r) = \int_{B(x,r)\cap\Omega} |\nabla u|^2 (r^2-|y-x|^2)\,dm(y),$$
and define the Kukavica--Nystr\"om frequency function
$$N(x,r) = \frac{I(x,r)}{2\,H(x,r)}.$$
We also write
$$h(x,r) = \frac{H(x,r)}{m(B(x,r))},$$
so that whenever $B(x,r)$ is a ball for which $B(x,2r) \cap \partial \Omega \subset \Sigma$, one has (Lemma \ref{lem:true_monotone})
$$N(x,r) = \frac r2\,\partial_r \log h(x,r).$$
When we want to emphasize the dependence on the function $u$, we write $H_u$, $I_u$, $h_u$, and $N_u$. Finally, we say that $u$ \emph{vanishes to infinite order} at a point $x\in\pom$ if
$$\limsup_{r\to 0} \frac{h(x,2r)}{h(x,r)} = \infty,$$
and otherwise we say that $u$ \emph{vanishes to finite order} at $x$. 

Our main results concern the behavior of $u$ near boundary points $x \in \Sigma$ where $u$ has locally zero Dirichlet data. Our first result characterizes infinite order of vanishing in terms of the frequency function $N(x,r)$:
\begin{theorem}\label{teo1}
For any point $x\in\Sigma$, the following are equivalent:
\begin{itemize}
\item[(a)] $u$ has vanishes to infinite order at $x$.
\vspace{1mm}
\item[(b)] For all $1<a\leq 2$, $\ds\lim_{r\to 0} \frac{h(x,ar)}{h(x,r)} = \infty$.
\vspace{1mm}
\item[(c)] $ \lim_{r\to 0}N(x,r) = \infty$.
\end{itemize}
\end{theorem}
One of the subtle but important points of Theorem \ref{teo1} is that it rules out the possibility that $\liminf_{r \ra 0} h(x,2r)/h(x,r) < \infty $ but $\limsup_{r \ra 0} h(x,2r)/h(x,r) = \infty$. For points $x \in \Sigma$ where $u$ vanishes to finite order, all blowups of $u$ at $x$ are given by homogeneous harmonic polynomials, as is the case for harmonic functions in the interior.
\begin{theorem}\label{teo2}
If $u$ vanishes to finite order at $x\in\Sigma$, then $N(x,0):=\lim_{r\to 0}N(x,r)$ exists and is a non-zero natural number. In this case,  
\begin{itemize}
\item[(a)] Any blowup of $u$ at $x$ is a non-zero homogeneous harmonic polynomial of degree $N(x,0)$ times the characteristic function of a half-space, with the polynomial vanishing at the boundary of the half-space.

\item[(b)] It holds that $N(x,0)=1$ if and only if there exists a neighborhood $U_x$ of $x$ such that $u$ does not change sign in $U_x\cap\Omega$. In this case the blowup is unique.
\end{itemize}
\end{theorem}
A blowup of $u$ at $x$ is a weak limit in $L^\infty_{\mathrm{loc}}(\R^n)$ of functions of the form
\begin{equation}\label{equk}
	u_k(y) = \frac1{h(x,r_k)^{1/2}}\,u\big(r_k y+x\big),
\end{equation}
with $r_k\to0$ (assuming that the functions converge). 
We do not know if the blowup in Theorem \ref{teo2} is unique when $N(x,0) > 1$. On the other hand, we are able to show that there are not too many points $x \in \Sigma $ where $u$ vanishes to infinite order.
\begin{theorem}\label{teoMinkowski}
For any compact set $K\subset\Sigma$, the Minkowski dimension of the set of points in $K$ where $u$ vanishes to infinite order is at most $(n-2)$.
\end{theorem}

Our last result is one on the set of singular points $x \in \Sigma$. We say that a point $x\in\Sigma$ is \emph{singular} for $u$ if $u$ vanishes to infinite order at $x$, or $N(x,0) \ge 2$ (in the latter case, $N(x,0) \in \N$ by Theorem \ref{teo2}). Combining the ideas of Theorem \ref{teoMinkowski} with the main theorem of \cite{Naber-Valtorta}, we prove:
\begin{theorem}\label{teoHausdorff}
The Hausdorff dimension of the set of singular points in $\Sigma$  is at most $(n-2)$.
\end{theorem}

Our choice of the definition of singular points $x \in \Sigma$ is motivated by free boundary problems, where one often defines singular points to be those points whose blowups are superlinear (or whose limiting frequency is not the lowest possible value). This notion does \emph{not} coincide with the boundary subset where $\nabla u$ vanishes. Indeed, for $C^1$ domains, there may exist points $x\in\Sigma$ such that $\nabla u(x)=0$, in the sense that
\begin{equation}\label{eqn:sing_prime}
	\lim_{r\to0} \frac{h(x,r)}{r^2}=0,
\end{equation}
which are not singular. To see this, consider a $C^1$ function $f:\R\to\R$ with compact support which equals  $f(t) = |t|/|\log|t||$ in a neighborhood of the origin (understanding that $f(0)=0$).
Let $\Omega\subset\R^2$ be the (open) epigraph of $f$ and let $u$ be the Green function with pole at $\infty$ for $\Omega$. Then one can check that the origin ${\mathrm O}=(0,0)$ is a non-singular point (i.e., $N({\mathrm O},0)=1$) but $\nabla u({\mathrm O})=0$. Moreover, the set of points where $\nabla u(x) = 0$ in the sense of \eqref{eqn:sing_prime} can have Hausdorff dimension equal to $(n-1)$ even in a $C^1$ domain \cite{CJPP}, which further justifies our choice of the word \emph{singular} in Theorem \ref{teoHausdorff}.

\subsection*{Discussion of techniques and relation to the literature}

As in many unique continuation results for solutions to elliptic equations, our theorems largely depend on the monotonicity properties of the frequency function $N(x,r)$. We choose to work with the frequency introduced by Kukavica and Nystr\"{o}m in \cite{KN}, who studied boundary unique continuation in $C^{1,\mathrm{Dini}}$ domains. In this context, the regularity of the boundary $\partial \Omega$ plays a crucial role; if $\Omega$ is convex, then $N(x,r)$ is monotone when $x \in \Sigma$ and $r$ is small enough \cite{AEK95}. Similarly, for $C^{1,\mathrm{Dini}}$ domains, $N_u(x,r)$ is almost-monotone in the sense that $(\partial_r \log(N(x,r)))_-$ is integrable for $r$ near $0$, and so in any case \emph{$N(x,r)$ is bounded} \cite{AE} (see also \cite{KN}). Boundedness of $N(x,r)$ then allows one to conclude that $u^2 \; dy$ is uniformly doubling near points $x \in \Sigma \cap K$ for any compact $K$. Once one has established such boundedness, it is then possible to employ the sophisticated stratification techniques of Naber-Valtorta to obtain Minkowksi estimates on $\mathcal{C}(u)$ as in \cite{Mccurdy23} or \cite{KZ22}, but of course much work is still needed.

In the setting of a domain $\Omega$ which is merely $C^1$, we do not even know that $N(x,r)$ is bounded for $r$ sufficiently small, i.e., whether there exist points $x \in \Sigma$ where $u$ vanishes to infinite order. Despite this obstacle, the second author in \cite{Tolsa-CPAM} was able to combine two crucial facts to still obtain boundary unique continuation in small-constant Lipschitz domains. In order to elucidate these ideas without too many technical details, we summarize the two main points in a way which is not technically true, but still captures the essence of the main arguments (and so in particular, the inequalities in the paragraph to follow should not be taken literally).

First, even though $N(x,r)$ may not be bounded, it \textit{is} quasi-monotone with a very good constant in the sense that whenever $x \in \Sigma$ and $B(x,2r) \cap \partial \Omega \subset \Sigma$, one has 
\begin{align}\label{eqn:intro_doubling}
	N(x,r) \le (1+\epsilon)N(x,2r)
\end{align}
for $\partial \Omega$ flat enough depending on $\epsilon$. The inequality \eqref{eqn:intro_doubling} on its own of course permits the possibility that $N(x,r)$ blows up (in a slow polynomial way) as $r \rightarrow 0$, but in an averaged sense this cannot be true. Indeed, the second key ingredient is a sort of hyperplane lemma in the spirit of \cite{Logunov1}, which says that $N(y,2^{-k}r) \ge N_0 \gg 1$ for all $y \in B(x,r)\cap \partial \Omega$ and some large fixed $k$ implies that $N(x,r) \ge 2N_0$. In other words, there must be some sizeable chunk of points $y \in B(x,r/2) \cap \partial \Omega$ for which $N(y,2^{-k}) \le N(x,r)/2$, and so morally one deduces an inequality of the type
\begin{align}\label{eqn:intr_avg}
	\int_{ B(x,r) \cap \Sigma  } N(y, 2^{-k}t) \; d\sigma(y) \le (1 - c) \int_{B(x,r) \cap \Sigma} N(y, t) \; d\sigma(y)
\end{align}
for $0 < t \le r$, some fixed $c  \in (0,1)$ very small and $k \in \N$ large depending on $\epsilon$ in \eqref{eqn:intro_doubling} and the dimension $n$. Again, the inequality \eqref{eqn:intr_avg} is not literally true for all such $t >0$, but it does hold when all $N(y,2^{-k}t)$ are uniformly large, say.

The conclusion of \eqref{eqn:intr_avg} is that on average (with respect to surface measure), $N(y,r)$ is decreasing (even geometrically) in the variable $r$, and so on average (with respect to surface measure) $N(y,r)$ should be bounded in $r$. However, even more is true; Gallegos showed using the same hyperplane lemma that the set of points in $x \in \Sigma$ where $\limsup_{r \ra 0}N(x,r) \ge 3/2$ resembles a Cantor-type set of dimension $(n-1-c_n)$, where $c_n >0$ is a small dimensional constant \cite{Gallegos}. The precise $c_n$ is difficult to compute in practice. It comes from the hyperplane lemma and the size of that ``sizeable chunk'' where the frequency function drops by a factor of $1/2$.

In order to obtain the dimension $(n-2)$ as in Theorems \ref{teoMinkowski}--\ref{teoHausdorff}, we then need a new tool to say that for many points $y \in B(x,r) \cap \partial \Omega$, $N(y,2^{-k}r)$ drops by a multiplicative factor when $N(x,r)$ is large. Here, ``many'' means outside a set of bad points that looks $(n-2)$-dimensional; for a more precise statement see Main Lemma \ref{cor:main_tool}. In order to prove this lemma, we show that a certain boundary simplex lemma holds (see Lemma \ref{lem:triangle_pinching}). Roughly speaking, this lemma asserts that such a collection of bad points can only accumulate near the boundary of a convex set of dimension $(n-1)$. Hence, this set of bad points looks $(n-2)$-dimensional.

Such a frequency dropping property is very much related to the techniques developed by Logunov and Malinnikova in studying propagation of smallness results for solutions to elliptic equations \cite{LM18, LM-ICM}. In particular, if $v$ solves $-\divv(A \nabla v) = 0 $ in $B_1 \subset \R^n$ with $A$ symmetric, uniformly elliptic, and Lipschitz, then 
\begin{align}\label{eqn:prop_smallness}
	\sup_{B_{1/2}} \abs{\nabla v} \le C \left( \sup_{F} \abs{\nabla v} \right)^\alpha \left( \sup_{B_1} \abs{\nabla v} \right)^{1-\alpha} 
\end{align}
for any $F \subset B_{1/2}$ with dimension bigger than $(n-1-c_n)$, where $C > 1 $ and $\alpha \in (0,1)$ depend just on the set $F$. Here, $c_n >0$ is again a small dimensional constant, which in practice is not so easy to compute and comes from the hyperplane lemma of \cite{Logunov1}. Foster and Gallegos recently extended the inequality \eqref{eqn:prop_smallness} for all analytic coefficients $A$ and for all sets $F \subset B_{1/2}$ of Hausdorff dimension larger than $(n-2)$, but was left open for $A$ just Lipschitz continuous \cite{FG25}. Using similar techniques to those in this paper, the first author was able to extend \eqref{eqn:prop_smallness} to all $A$ which are Lipschitz and to all $F \subset B_{1/2}$ with Hausdorff dimension larger than $(n-2)$. See \cite{Jeznach-preprint} for more discussion and literature.

\subsection*{Organization of the paper}

In Section \ref{sec:frequency}, we study the monotonicity properties of the frequency function $N(x,r)$ and its integrated variants $N_a(x,r)$. In Section \ref{sec:first_teos}, we prove Theorems \ref{teo1} and \ref{teo2} after first delving into some preliminaries on blowups of $u$ at the boundary. In Section \ref{sec:main}, we introduce a maximal frequency function $N_a^*(Q)$ on dyadic cubes $Q \subset \Sigma$, and prove the Main Lemma \ref{cor:main_tool}. This key lemma says that when $N_a^*(Q)$ is large, then the subcubes of $Q$ where $N_a^*$ does not drop by a multiplicative factor looks at most $(n-2+\eta)$--dimensional, where $\eta > 0$ is arbitrarily small. This is where the dimensionality $(n-2)$ comes from in Theorems \ref{teoMinkowski} and \ref{teoHausdorff}. We prove this by first showing a sort of boundary simplex lemma inspired by the simplex lemma of Logunov \cite{Logunov1}; see Lemma \ref{lem:triangle_pinching}. In Section \ref{sec:minkowski}, we use the Main Lemma \ref{cor:main_tool} and some probabilistic estimates to prove Theorem \ref{teoMinkowski}, and then using the main result of \cite{Naber-Valtorta}, we prove Theorem \ref{teoHausdorff} in Section \ref{sec:hausdorff}.

\subsection*{Notation and conventions}

Our ambient space is $\R^n$ for $n \ge 2$. We use $B(x,r)$ to denote the (Euclidean) open ball with center $x \in \R^n$ and radius $r > 0$, and similarly, if $F \subset \R^n$ is a set, then $B(F,r)$ is the $r$-tubular neighborhood of $F$:
\begin{align*}
	B(F,r) \coloneqq \bigcup_{x \in F} B(x,r).
\end{align*}
We use $m$ for Lebesgue measure on $\R^n$, but usually just write $dm(y) = dy$. Also, we often use the average integral symbol
\begin{align*}
	\fint_E f \; dx = m(E)^{-1} \int_E f \; dx.
\end{align*}
Finally, as is usually the case, we use $C > 1$ and $c \in(0,1)$ to denote large and small constants which may change line by line. 

\subsection*{AI Disclosure}
The authors used AI to check for typos, spelling, notation, and readability. AI was not used in the development of the mathematics or the writing of this manuscript.

\vv

% *************************************************************************************************

\section{The frequency function and its monotonicity properties}\label{sec:frequency}

In this section, we recall the (almost) monotonicity properties of the Kukavica--Nystrom frequency function in small-constant Lipschitz domains. Recall that this frequency function is defined by 
\begin{align*}
	N(x,r) \coloneqq \frac{ \int_{B(x,r)} \abs{\nabla u}^2 (r^2 - \abs{y-x}^2)  \; dy}{ 2\int_{B(x,r) } u^2 \; dy } = \frac{I(x, r)}{2\,H(x, r)},
\end{align*}
where the understanding (as in explained in the introduction) is that we extend $u$ by zero in $\Omega^c$. Often, we will have intermediate results that hold when $\partial \Omega$ is locally given by the graph of a (small-constant) Lipschitz function. It will be convenient to give this assumption a name:
\begin{defn}\label{defn:tau_lip}
	For $x \in \partial \Omega$ and $R > 0$, we say that $\partial \Omega$ is $\tau$-Lipschitz in $B(x,R)$ provided that, after rotating $\Omega$ about $x$, there is a Lipschitz function $f:\R^{n-1} \ra \R$, with $\|{\nabla f}\|_\infty \le \tau$ so that if $x = (x', x_n)$, then $f(x') = x_n$, $\nabla f(x') = 0$, and $\Omega \cap B(x,R)$ agrees with the region above $f$ in the sense that 
	\begin{align*}
		\Omega \cap B(x,R) = \{ (y', y_n) : y_n > f(y') \} \cap B(x,R).
	\end{align*}
	Of course the above implies that $\partial \Omega \cap B(x,R) = \{(y', y_n) : y_n = f(y') \} \cap B(x,R)$.
	
	Additionally, we say that $\partial \Omega$ is $\tau$-Lipschitz in $B(x,R)$ in the $e_n$ direction if we want to emphasize in the above that no rotation of $\Omega$ about $x$ is needed.
\end{defn}
As in the introduction, we will always assume the following: 
\begin{align}\label{assmpt}
	0 \ne u \in C(\overline{\Omega}), \; -\Delta u = 0 \text{ in } \Omega, \text{ and } u\equiv 0 \text{ on } \Sigma \subset \partial \Omega,
\end{align}
where $\Omega \subset \R^n$ is bounded $C^1$ domain and 
$\Sigma \subset \partial \Omega$ is a relatively open subset. First, we recall following (true) monotonicity statement for balls $B(x,R)$ so that $\Omega \cap B(x,R)$ is star-shaped.
\begin{lemma}\label{lem:true_monotone}
	Let $B(x,R)$ be a ball meeting $\Omega$ so that $B(x, R) \cap \partial \Omega \subset \Sigma$. Then we have \begin{align*}
		\partial_r h(x,r) =	\partial_r \log \left ( r^{-n} \int_{B(x,r)} u^2 \;dy   \right)  & = \frac{2\,N(x,r)}r,  \; \; 0 < r \le R.
	\end{align*}
	If in addition, we have that 
	\begin{align*}
		\frac{ \partial_r N(x,r)}{N(x,r)} \ge \frac{ \int_{\partial \Omega \cap B(x,r)} \abs{\nabla u}^2 (r^2 - \abs{y-x}^2) (y-x) \cdot \nu(y) \; d\sigma(y)     }{ r \int_{B(x,r)} \abs{\nabla u}^2 (r^2 - \abs{y-x}^2) \; dy   },
	\end{align*}
	so that if $\Omega\cap B(x,R)$ is star-shaped with respect to $x$, then 
	\begin{align*}
		\partial_r  N(x,r) \ge 0, \; 0 < r \le R.
	\end{align*}
\end{lemma}

\begin{proof}
	For convenience write $N(r) = N(x,r)$ and similarly for $H(r)$ and $I(r)$. Ignoring problems about differentiability, let us compute. First we have,
	\begin{align}\label{eqdrH}
		\partial_r H(r) & = \partial_r  \int_{B(x,r)} u^2 \; dy \\
		& = \frac{n}{r} H(r) + \frac{2}{r} \int_{B(x,r)} u \nabla u \cdot (y-x) \; dy.\nonumber
	\end{align}
	Also, we have (using that $u$ has zero Dirichlet data on $\partial \Omega$),
	\begin{align}\label{eqIparts}
		2\int_{B(x,r)} u \nabla u \cdot (y-x) \; dy & = - \frac 1 2 \int_{B(x,r)} \nabla(u^2) \cdot \nabla( r^2 - \abs{y-x}^2  ) \; dy \\
		& = \int_{B(x,r)} \abs{\nabla u}^2 (r^2 - \abs{y-x}^2) \; dy = I(r).\nonumber
	\end{align}

	On the other hand, we have that 
	\begin{align}\label{eqdrI}
		\partial_r  I(r) &  = \partial_r  \int_{B(x,r)} \abs{\nabla u}^2 (r^2 - \abs{y-x}^2) \; dy \\
		& = 2 r \int_{B(x,r)} \abs{\nabla u}^2 \; dy \nonumber\\
		& = \frac{2 I(r)}{r}  + \frac 2 r \int_{B(x,r)} \abs{\nabla u}^2 \abs{y-x}^2 \; dy  \nonumber\\
		& = \frac{2I(r)}{r} - \frac{1}{ r} \int_{B(x,r)} \abs{\nabla u}^2 \nabla(r^2 - \abs{y-x}^2) \cdot (y-x) \; dy.\nonumber
	\end{align}
	We integrate by parts in the last term,
	\begin{align*}
		- \frac{1}{r} \int_{B(x,r)} \abs{\nabla u}^2 & \nabla (r^2 - \abs{y-x}^2) \cdot (y-x) \; dy \\
		& =\frac 1 r \int_{B(x,r)} \divv(\abs{\nabla u}^2 (y-x)) (r^2 - \abs{y-x}^2) \;dy \\
		& \qquad - \frac 1 r  \int_{\partial \Omega \cap B(x,r)} \abs{\nabla u}^2 (r^2 - \abs{y-x}^2) (y-x) \cdot \nu(y) \; d\sigma(y) \\
		& =  \frac{n I(r)}{r }  + \frac 1 r \int_{B(x,r)} \left(   \sum_{ij}  2u_{y_i} u_{y_i y_j} (y_j-x_j)  \right)   (r^2 - \abs{y-x}^2) \; dy \\
		& \qquad - \frac 1 r \int_{\partial \Omega \cap B(x,r)} \abs{\nabla u}^2 (r^2 - \abs{y-x}^2) (y-x) \cdot \nu(y) \; d\sigma(y) \\
		& = \frac{(n-2) I(r)}{r} + \frac 4 r \int_{B(x,r)} (\nabla u \cdot (y-x))^2 \; dy \\
		& \qquad + \frac 1 r \int_{\partial \Omega \cap B(x,r)}  \abs{\nabla u}^2  (r^2 - \abs{y-x}^2) (y-x) \cdot \nu(y) \;d\sigma (y) 
	\end{align*}
	since the fact that $u \equiv 0$ on $\partial \Omega \cap B(x,r)$ implies that $\nabla u = \nu(y) (\nabla u \cdot \nu(y))$, so then $\sum_{ij} u_{y_i} u_{y_j} (y_j- x_j) \nu_i(y) = (\nabla u \cdot (y - x))( \nabla u \cdot \nu(y) ) = \abs{\nabla u}^2 (y-x) \cdot \nu(y)$ on $\partial \Omega \cap B(x,r)$. 
	
	In conclusion, we have that 
	\begin{align*}
		\frac{\partial_rN(r)}{N(r)} & = \frac{\partial_rI(r)}{I(r)} - \frac{\partial_rH(r)}{H(r)} \\
		& = \frac{2}{r} \left(  \frac{ \int_{B(x,r)} (\nabla u \cdot (y-x))^2 \; dy }{\int_{B(x,r)} u \nabla u \cdot(y-x) \; dy  } - \frac{\int_{B(x,r)} u \nabla u \cdot(y-x) \; dy  }{  \int_{B(x,r)} u^2 \; dy }     \right) \\
		& \qquad  + \frac{ \int_{\partial \Omega \cap B(x,r)} \abs{\nabla u}^2 (r^2 - \abs{y-x}^2) (y-x) \cdot \nu(y) \; d\sigma(y)     }{ \int_{B(x,r)} \abs{\nabla u}^2 (r^2 - \abs{y-x}^2) \; dy   } \\
		& \ge \frac{ \int_{\partial \Omega \cap B(x,r)} \abs{\nabla u}^2 (r^2 - \abs{y-x}^2) (y-x) \cdot \nu(y) \; d\sigma(y)     }{ \int_{B(x,r)} \abs{\nabla u}^2 (r^2 - \abs{y-x}^2) \; dy   }
	\end{align*}  
	by Cauchy-Schwarz. Hence in the case that $\Omega$ is star-shaped with respect to $B(x,R)$, we have that 
	\begin{align*}
		\abs{\nabla u}^2 (r^2 -\abs{y-x}^2) (y-x) \cdot \nu(y) \ge 0 \text{ on } \partial \Omega \cap B(x,r),
	\end{align*}
	and thus $\partial_rN(r) \ge 0$.
\end{proof}

When $\partial \Omega$ is $\tau$-Lipschitz in $B(x,R)$ and $\partial \Omega \cap B(x,R) \subset \Sigma$, we have a suitable version of almost-monotonicity of the frequency function, in an integrated sense. For each $a > 1$ and $ar < R$ as in the previous lemma, we define
\begin{equation}\label{eqn:frequency_a}
	\begin{split}
		\log(a) N_a(x,r)  \coloneqq \int_{r}^{ar} \frac{N(x,t)}{t} \; dt & \equiv \frac12\log  \frac{ h(x,ar) }{h(x,r) }  \\
		&  = \frac12 \log \left( \frac{ \int_{B(x,ar)} u^2  }{\int_{B(x,r)}  u^2   } \right) - \frac{n \log(a)}2,
	\end{split}
\end{equation}
where the second equality follows from Lemma \ref{lem:true_monotone} and integrating. The function $N_a(x,r)$ is an averaged version of $N(x,r)$ which will  turn out to be useful because of the almost-monotonicity result of Corollary \ref{cor:almost_monotone}. We remark that $N_a$ for fixed values of $a$ has already been used in the works \cite{LMNN,CJPP}, but for our case, it will be necessary to use $a > 1$ with $a \approx 1$ and compare it with $N_b$ for other values of $b > 1$.

Notice that if $k \in \N$ and $1 < b \le a^k$, then 
\begin{align}\label{eqn:switch_a_upper}
	N_{b}(x,r) \le \frac{\log(a)}{\log(b)} \sum_{j=0}^{k-1}N_a(x, a^j r),
\end{align}
while if $1 < a^k \le b$, then we instead have
\begin{align}\label{eqn:switch_a_lower}
	N_b(x,r) \ge \frac{\log(a)}{\log(b)} \sum_{j=0}^{k-1}N_a(x, a^jr).
\end{align}
In the case $1 < b = a^k$, we have the identity 
\begin{align}\label{eqn:switch_a_eq}
	N_{a^k}(x,r) = \frac{1}{k} \sum_{j=0}^{k-1} N_a(x, a^j r).
\end{align}
In particular, we have the following straight-forward computation:
\begin{lemma}\label{lem:change_a}
	Suppose that $a > 1$ is so that $a-1$ is sufficiently small. Then for each $b > 3/2 $, we have that 
	\begin{align*}
		N_b(x,r) & \le \left(1 + C(a-1)  \right) \sup_{s \in (r, br )} N_a(x, s) \\
		N_b(x,r) & \ge \left( 1 - C (a - 1)  \right) \inf_{ s \in (r, (b/a)r)   } N_a(x, s),
	\end{align*}
	for some absolute constant $C > 1$, whenever $B(x,r)$ is a ball meeting $\Omega$ so that $B(x, abr) \cap \partial \Omega \subset \Sigma$. 
\end{lemma}
\begin{proof}
	First choose $k \in \N$ so that $a^k \le b \le a^{k+1}$, and notice that 
	\begin{align}\label{eqn:a_close_b}
		\abs{ a^k - b  } +  \abs{a^{k+1} - b} \le \abs{ba- b} + \abs{b/a - b} \le C b(a-1)
	\end{align}
	for all $a $ sufficiently close to $1$. Setting $S \coloneqq \sup_{s \in (r, br)} N_a(x,s)$ and using the inequality \eqref{eqn:switch_a_upper}, we see that 
	\begin{align*}
		N_b(x,r) & \le \frac{\log(a)}{\log(b)} \sum_{j=0}^k N_a(x, a^j r) \le \frac{\log(a^{k+1})}{\log(b)} S \le (1 + C (a-1)) S,
	\end{align*}
	where the last inequality comes from expanding the logarithm and using \eqref{eqn:a_close_b}. The proof of the lower bound is essentially the same, where instead one uses \eqref{eqn:switch_a_lower}.
\end{proof}

Next, we state our almost monotonicity result for $N_a$ whenever $\partial \Omega$ is locally a small-constant Lipschitz graph. Similar flavors of the following result have already appeared in, for example, \cite{Tolsa-CPAM, LMNN,CJPP}.

\begin{coro}\label{cor:almost_monotone}
	For each $a,\gamma_0 \in (1,2]$ and $\epsilon > 0$, there exists $\tau > 0$ so that the following holds. 
	
	Suppose that $x \in \partial \Omega$, $B(x,R) \cap \partial \Omega \subset \Sigma$, and $\partial \Omega$ is $\tau$-Lipschitz in $B(x,R)$. Then 
	\begin{align*}
		N_a(x,r) \le (1 + \epsilon) N_a(x, t), \; \; \text{ for }  \; \;  \gamma_0 r < t < 4r < R/4.
	\end{align*}
\end{coro}
\begin{proof}
	
	First we remark the following fact for any measurable $g:(0, \infty) \ra (0, \infty)$ which is non-decreasing. If one considers the non-trivial intervals $(a_i, b_i) \subset (0, \infty)$ so that $a_1 \le a_2$ and $b_1 \le b_2$, then when the intervals are disjoint (i.e., $b_1 < a_2$) we notice that 
	\begin{align*}
		\int_{a_1}^{b_1} \frac{g(t)}{t} \; dt \le g(b_1) \int_{a_1}^{b_1} \frac{dt}{t} \le \frac{\log(b_1/a_1)}{\log(b_2/a_2)} \int_{a_2}^{b_2} \frac{g(t)}{t} \; dt.
	\end{align*}
	Otherwise we have that $a_2 \le b_1$, and so we see similarly that 
	\begin{align*}
		\int_{a_1}^{a_2} \frac{g(t)}{t} \; dt \le g(a_2) \int_{a_1}^{a_2} \frac{dt}{t} \le \frac{\log(a_2/a_1)}{\log(b_2/b_1)} \int_{b_1}^{b_2} \frac{g(t)}{t} \; dt.
	\end{align*}
	In either case, we conclude that 
	\begin{align}\label{eqn:int_nondecr_p}
		\int_{a_1}^{b_1} \frac{g(t)}{t} \; dt \le \max \left \{ 1, \frac{\log(b_1/a_1)}{\log(b_2/a_2)}, \frac{\log(a_2/a_1)}{\log(b_2/b_1)} \right \} \eqqcolon D.
	\end{align}
	
	To ease notation, assume $x = 0 \in \partial \Omega$. Since $\partial \Omega$ is $\tau$-Lipschitz in $B(0,R)$, after rotating $\Omega$ we may assume that $\Omega$ takes the form 
	\begin{align*}
		\Omega  = \{ (x', x_n) \; : \; x_n > f(x')\}, \; \; f(0) = 0 = \abs{\nabla f (0) },
	\end{align*} 
	where $f$ is $\tau$-Lipschitz. For $h> 0 $ small, consider the point $x_h = rh e_n = (0, rh)$. Using the definition of $N_a(0, t)$, we compute for $r < R/8$,
	\begin{align*}
		2\,N_a(0, r(1+ h)) & =  \log_a \left( \frac{  H(0,ar(1+h))   }{H(0, r(1+h))}  \right) - n  \\
		& \le  \log_a \left(    \frac{H(x_h,ar(1+h) + rh)  }{ H(x_h,r) } \right) - n \\
		& = \log_a \left(    \frac{ h(x_h,ar(1+h) + rh)  }{h(x_h,{r})}\right) + n \left( \frac{ \log(a(1+h)+h)  }{\log(a)}  - 1   \right)\\
		& = \log(a)^{-1} \left(   \int_{r}^{ar(1+h) + rh} \frac{N(x_h, t)}{t} dt  \right) + n \left( \frac{ \log(a(1+h)+h)  }{\log(a)}  - 1   \right).
	\end{align*}
	If $\tau$ is small enough (depending on $h$), then $N(x_h,t)$ is monotonic non-decreasing in $t$ for $ t \in (0, 8 r)$. Hence if we fix $1 < \gamma_0 \le \gamma  \le 4$, and $k \ge 3$, we deduce from \eqref{eqn:int_nondecr_p} with $a_1 = r$, $b_1 = ar(1+h) + rh$ and $a_2 = \gamma r(1+(k+1)h)$, $b_2 =  a \gamma r (1 + k h) - rh $, 
	\begin{align*}
		\int_{r}^{ar(1+h) + rh } \frac{N(x_h, t)}{t} \; dt \le D  \int_{  \gamma r(1 + (k+1)h) }^{a \gamma r(1 + k h ) -rh} \frac{ N(x_h,t) }{t} \; dt,
	\end{align*}
	with $D$ defined as in \eqref{eqn:int_nondecr_p}. Notice though that 
	\begin{align*}
		\frac{  \log(b_1/a_1)  }{ \log(b_2/a_2)} & = \frac{ \log(a + ah + h)   }{ \log( a (\tfrac{1 + kh}{1 + (k+1)h})- h/ (\gamma (1 + (k+1)h))    )} \ra 1,
	\end{align*}
	and also 
	\begin{align*}
		\frac{  \log(a_2/a_1)  }{ \log(b_2/b_1)  } & = \frac{  \log(\gamma (1 + (k+1)h))  }{\log(  \tfrac{  a\gamma (1 + kh) -h }{ a(1+h) }   )} \ra 1
	\end{align*}
	as $h \ra 0$, so that for all $h$ sufficiently small (depending on $\gamma_0$, $k$, $a$, and $\epsilon$), we have 
	\begin{align*}
		2\,N_a(0,  r(1+h)) & \le  (1 + \epsilon)  \log_a \left( \frac{ h(x_h, a \gamma r(1 + kh) - rh) ) }{ h(x_h, \gamma r(1+(k+1)h)) }  \right) + n \left( \frac{ \log(a(1+h)+h)  }{\log(a)}  - 1   \right) \\
		& \le  (1 + \epsilon) \log_a  \left( \frac{ H(x_h, a \gamma r(1 + kh) - rh) ) }{ H(x_h, \gamma r(1+(k+1)h)) }  \right) \\
		& \qquad  + n \left( \frac{ \log(a(1+h)+h)  }{\log(a)}  - 1   - (1 + \epsilon) \frac{\log(  \tfrac{a\gamma (1  + kh) - h }{\gamma(1+(k+1)h)}   )}{\log(a)} \right) \\
		&  \le   (1 + \epsilon)  \log_a  \left( \frac{ H(0,  a \gamma r(1 + k h)   ) }{H(0, \gamma r(1+k h))  }  \right) \\
		& \qquad  + n \left( \frac{ \log(a(1+h)+h)  }{\log(a)}  - 1   - (1 + \epsilon) \frac{\log(  \tfrac{a\gamma (1  + kh) - h }{\gamma(1+(k+1)h)}   )}{\log(a)}  \right).
	\end{align*}
	Recalling the definition of $N_a$, we obtain for $h$ sufficiently small (depending on $\epsilon$, $a$, $\gamma_0$, and $k$),
	\begin{align*}
		N_a(0,r(1+h)) \le (1 + \epsilon) N_a( 0, \gamma r (1 + kh)  ) + 2 \epsilon.
	\end{align*}
	Since $\gamma \in (\gamma_0, 4)$ was arbitrary, and since we have the uniform bound from below $N_a(0, t) \gtrsim 1$ (for $\tau$ small), the Lemma follows as long as we take $h$ small enough. 
\end{proof}

From the definition of $N_a(x, r)$, it is also straight-forward to check that shifting the center $x$ by a small amount does not greatly change the value of $N_a$, as in the following lemma.

\begin{lemma}\label{lem:change_cent_N_a}
	Suppose $0 \in \partial \Omega$ and $\partial \Omega \cap B(0,R) \subset \Sigma$. Then for $1 < a \le 4$, $0 < r < R/4$, $\abs{x}/r \le \min \{1 , a-1\}/4$, defining $\tilde{a} = \tfrac{a - \abs{x}/r}{1 + \abs{x}/r}$, we have  
	\begin{align*}
		N_a(0,r) \ge \left( 1 - C\frac{\abs{x}}{r \log(a)}   \right) N_{ \tilde{a}  }(x,  r+\abs{x}  ) - C_n/\log(a),
	\end{align*}
	where $C > 1$ is an absolute constant and $C_n > 1 $ depends just on the dimension. 
\end{lemma}
\begin{proof}
	As in the statement of the Lemma, let $\abs{x} \le r/4$ so that in addition, $\abs{x}/r \le (a-1)/4$ implies that $\tilde{a} > 1$. Then using the definition of $N_a$, we use the fact that 
	\begin{align*}
		B(x, ar-\abs{x}) \subset B(0,ar), \qquad B(x, r+\abs{x}) \supset B(0,r)
	\end{align*}
	to obtain for $\tilde{a} \coloneqq \tfrac{ a - \abs{x}/r  }{ 1+\abs{x}/r  }$,
	\begin{align*}
		2\,N_a(0, r) & = \log_a \left(  \frac{ h(0,ar)  }{ h(0,r) }  \right) \\
		& \ge  \log_a \left(  \frac{ h(x,ar-\abs{x})   }{ h(x,r+\abs{x})  }  \right) -  \frac{C_n}{\log(a)} \\
		& = 2\frac{\log( \tilde{a}  ) }{\log(a)    } \,  N_{\tilde{a}}(x,  r+\abs{x}  ) - \frac{C_n}{\log(a)}.
	\end{align*}
	Writing $\tilde{a} = a  - \tfrac{(a+1)\abs{x}/r}{  1 + \abs{x}/r  }$, we expand $\log(\tilde{a})$ to see that 
	\begin{align*}
		\frac{\log(\tilde{a})}{\log(a)} \ge 1 - \frac{C \abs{x} }{r \log(a) },
	\end{align*}
	which completes the proof of the Lemma. 
\end{proof}

Before moving on from this section, we shall need one more almost-monotonicity result for $N(x,r)$ for balls $B(x,r)$ when $u^2$ has relatively little mass near $\partial \Omega$. For $x \in \R^n$ and $ \eta \in (0,1)$ small, we define the sets
\begin{align*}
	R_\eta(x,r) \coloneqq \bigcup_{y \in \partial \Omega \cap \partial B(x,r)} B(y, \eta r).
\end{align*}
Note that in applications of the estimate that follows, $\delta$ will be very small, and the frequency of $u$ associated to the ball $B(x,r(1-\eta/2))$ will be very large, depending on $\eta$. 
\begin{lemma}\label{lem:almost_monoton_bdry}
	For each $\eta \in (0,1)$ sufficiently small, there exists $\tau$ depending on $\eta$ so that the following holds. 
	
	Suppose that $0 \in \partial \Omega$, $B(0,R) \cap \partial \Omega \subset \Sigma$, and $\partial \Omega$ is $\tau$-Lipschitz in $B(0,R)$. Then if $\abs{x} \le \eta r/ 16$ and $0 < r <R/2$ are such that 
	\begin{align}
		\int_{R_\eta(x,r)} u^2 \le \delta \int_{B(x,r)} u^2 
	\end{align}
	for some $\delta >0$, then we have 
	\begin{align}
		\partial_t  N(x,t)|_{t= r} \ge - \frac{C_{n, \eta}}{r} \left(  \delta + \frac{ \int_{  B(x,r(1 - \eta/2))} u^2    }{  \int_{ B(x,r)  } u^2  }  \right),
	\end{align}
	where $C_{n, \eta} >1$ depends just on $n$ and $\eta$. 
\end{lemma}

\begin{proof}
	From Lemma \ref{lem:true_monotone}, we have that 
	\begin{align}\label{eqn:prev_lemma}
		\partial_r  N(x,r) \ge - r^2 \dfrac{ \int_{\partial \Omega \cap B(x,r)} \abs{\nabla u}^2 \; d\sigma   }{  \int_{B(x,r)} u^2 \; dy   },
	\end{align}
	so we need just estimate the right-hand side from above. To this end, we split the integral
	\begin{align*}
		\int_{\partial \Omega \cap B(x,r)} \abs{\nabla u}^2 \; d\sigma = \int_{   \partial \Omega \cap B(x,r) \cap R_{3\eta/4}(x,r)   } \abs{\nabla u}^2 \; d\sigma + \int_{ (\partial \Omega \cap B(x,r)) \setminus R_{3\eta/4}(x,r)} \abs{\nabla u}^2  \; d\sigma = I_1 + I_2.
	\end{align*}
	We estimate $I_1$ and $I_2$ essentially in the same way, using the Rellich identity
	\begin{align}\label{eqn:rellich}
		\int_{ \partial U } \abs{\nabla u}^2 (-e_n \cdot \nu ) \; d\sigma = - 2 \int_{\partial U } (\nabla u \cdot \nu) (\nabla u \cdot e_n ) \; d\sigma.
	\end{align}
	We apply the above to $U = \Omega \cap B(y,s)$ where $B(y,s)$ is a ball satisfying $\dist(y, \partial \Omega) < \eta s$ and $B(y,2s) \subset B(0,R)$. Since $u$ has zero trace on $\partial \Omega$ we have that $\abs{\nabla u } = \abs{\nabla u \cdot \nu}$ on $\partial \Omega$, and so since $ -e_n \cdot \nu \approx 1$ on $\partial \Omega$ for $\tau$ chosen small enough (after rotating $\Omega$), a straight-forward estimate yields
	\begin{align}\label{eqn:rellich_consequence}
		\int_{\partial \Omega \cap B(y,s)} \abs{\nabla u}^2 \; d\sigma \le C \int_{ \partial B(y,s) \cap \Omega  }  \abs{\nabla u }^2 \; d\sigma,
	\end{align}
	for an absolute constant $C  > 1$. Since $\partial \Omega$ is an $\tau$-Lipschitz domain, then we know $u$ vanishes in a H\"{o}lder way towards the boundary, and in fact, with exponent close to $1$: for all $z \in B(y, s) \cap \Omega $, we have that 
	\begin{align*}
		\abs{u(z)} \le C_{n, \eta} \left(  \fint_{ B(y,s(1 + \eta/16)) \cap \Omega } u^2   \right)^{1/2} \left( \frac{ \dist(z, \partial \Omega)  }{ s }  \right)^\alpha,
	\end{align*}
	where $\alpha = \alpha(\tau) \ra 1$ as $\tau \ra 0$. Choosing $\tau$ small enough so that $\alpha > 1/2$, interior estimates for gradients of harmonic functions gives us
	\begin{align*}
		\abs{\nabla u(z)}^2 \le C_{n, \eta}  s^{-2\alpha } \left(  \fint_{ B(y,s(1 + \eta/16)) \cap \Omega } u^2   \right)^{1/2} \dist(z, \partial \Omega)^{2\alpha -2}
	\end{align*}
	for all such $z$. In particular, combining with \eqref{eqn:rellich_consequence}, we obtain 
	\begin{align}
		\int_{  \partial \Omega \cap B(y,s) } \abs{\nabla u}^2 \; d\sigma & \le C_{n, \eta} s^{-2\alpha }\left (\fint_{B(y,s(1+\eta/16)) \cap \Omega } u^2 \right )   \int_{\partial B(y,s) \cap \Omega} \dist(z, \partial \Omega)^{2\alpha -2}  \; d\sigma(z) \; \nonumber \\
		& \le C C_{n, \eta} s^{-3} \int_{B(y,s (1+\eta/16)) \cap \Omega   } u^2 \label{eqn:grad_to_bulk}
	\end{align}
	for any such ball $B(y,s) \subset B(0,R)$ for which $\dist(y, \partial \Omega) < \eta s$.

	Dealing with $I_2$ is easier. Notice that as long as $\tau$ is sufficiently small, we have (by straightforward containment) and \eqref{eqn:grad_to_bulk}
	\begin{align*}
		I_2 & \le \int_{  \partial \Omega \cap B(  x, r(1 - 5 \eta/8) )  } \abs{\nabla u}^2 \; d\sigma  \le C C_{n, \eta} r^{-3} \int_{B(x, r(1-\eta/2)  )} u^2.
	\end{align*}
	To deal with $I_1$, one uses \eqref{eqn:grad_to_bulk} along with a covering of $\partial \Omega \cap B(x,r) \cap R_\eta(x,r)$ with balls of size comparable to $\eta$ to conclude also that 
	\begin{align*}
		I_1 \le C C_{n, \eta} r^{-3} \int_{ R_\eta(x,r) } u^2 \le \delta C_{n, \eta} r^{-3} \int_{B(x,r)} u^2.
	\end{align*}
	Putting these two estimates together and recalling \eqref{eqn:prev_lemma} gives the result.	
\end{proof}

% *************************************************************************************************

\section{Proof of Theorems \ref{teo1} and  \ref{teo2}}\label{sec:first_teos}

First, we need some auxiliary results. Our first Lemma deals with pseudo-blowup limits of $u$ at points $x \in \Sigma$. A \emph{pseudo-blowup} of $u$ at $x$ is a weak limit in $L^\infty_{\mathrm{loc}}(\R^n)$ of functions of the form
\begin{equation}\label{equk}
	u_k(y) = \frac1{h(x_k,r_k)^{1/2}}\,u\big(r_k y+x_k\big),
\end{equation}
with $r_k\to0$, $x_k\to x$ (assuming that the functions converge). 
In case that $x_k$ is constantly equal to $x$, we call this a blowup, as in Theorem \ref{teo2}. The following lemma says that non-trivial pseudo-blowups exist at the boundary, as long as we assume an appropriate doubling condition on $h$.
\begin{lemma}\label{lemblowup}
Let $\{x_k\}_{k\geq1}\subset\Sigma$ and $r_0>0$
be such that $B(x_k,2r_0)\cap\pom\subset \Sigma$ and, for some $1<a\leq2$ and $M>0$,
\begin{equation}\label{eqfiniteorder1}
\frac{h(x_k,ar)}{h(x_k,r)}\leq M\quad \mbox{ for all $k>0$ and $0<r\leq r_0$.}
\end{equation}
Suppose that the points $x_k$ converge to some $x\in\Sigma$ as $k\to\infty$ and let $\{r_k\}_{k\geq1}$ be a sequence of radii tending to $0$.
Then there exists a subsequence $\{k_j\}_j$ such that the following
holds:
\begin{itemize}
\item[(a)] The functions $u_{k_j}$ introduced in \rf{equk} 
converge
locally uniformly in $\R^n$ and strongly in $W^{1,2}_{\mathrm{loc}}(\R^n)$ to some function $v\in C(\R^n)\cap W^{1,2}_{\mathrm{loc}}(\R^n)$.
\item[(b)] There is an open half space $H$ with $0\in\partial H$ such that, denoting $T_{z,r}(y) = \frac{y-z}r$, the sets
 $T_{x_{k_j},r_{k_j}}(\Omega)$ and $T_{x_{k_j},r_{k_j}}(\pom )$ converge locally in Hausdorff distance to $H$ and $\partial H$, respectively.

\item[(c)] The function $v$ is  harmonic in $H$ and vanishes in $\R^n\setminus H$. 

\item[(d)] $v$ is not identically $0$ in $H$.
\end{itemize}
\end{lemma}

\begin{proof}
From an iterated application of \rf{eqfiniteorder1}, for any $A>1$, 
$$\limsup_{k\to\infty} h_{u_k}(0,A)^{1/2} = \limsup_{k\to\infty} \frac{h_{u}(x_k,Ar_k)^{1/2}}{h_{u}(x_k,r_k)^{1/2}}<\infty.$$
By the subharmonicity of $|u_k|$, this implies that the sequence $u_k$ is locally uniformly bounded. Further, the functions $u_k$ are uniformly H\"older continuous, since they are harmonic in $T_{x_k,r_k}(\Omega)$ and they vanish continuously in $T_{x_k,r_k}(\Sigma)$, which is a Lipschitz graph with uniform constant.
By the Ascoli-Arzel\`a theorem it follows that there is a subsequence $\{u_{k_j}\}_j$ that converges locally uniformly  to some continuous function in $v$ in $\R^n$. Further, this implies that
$$h_v(0,1)^{1/2} = \lim_{j\to\infty} h_{u_{k_j}}(0,1)^{1/2} = 1.$$
Thus $v$ does not vanish identically in $\R^n$. The properties (b) and (c) are also immediate.

Next we deal with the strong convergence  in $W^{1,2}_{\mathrm{loc}}(\R^n)$. 
We can assume that the sequence  of functions $u_{k_j}$ converges weakly to $v$ in $W^{1,2}_{\mathrm{loc}}(\R^n)$. Further, it suffices to prove that $\nabla u_{k_j}$ converges in $L^2_{\mathrm{loc}}(\R^n)$ to $\nabla v$, since the local uniform convergence implies the convergence of 
$u_{k_j}$ to $v$ in $L^2_{\mathrm{loc}}(\R^n)$.
Consider an arbitrary non-negative function $\vphi\in C_c^\infty(\R^n)$. We claim that
\begin{equation}\label{eqclaim193}
\lim_{j\to\infty}\int \vphi\,|\nabla u_{k_j}|^2\,dm = \int \vphi\,|\nabla v|^2\,dm.
\end{equation}
To prove this, consider an open ball $B$ containing $\supp\vphi$, and assume $j$ large enough so that $T_{x_{k_j},r_{k_j}}^{-1}(B)\cap \pom \subset \Sigma$. 
From the fact that $u$ vanishes continuously in $\Sigma$ and the Caccioppoli inequality, it follows that $u_{k_j}\in W^{1,2}(B)$, and
from the harmonicity of $u_{k,j}$ in $B\cap T_{x_{k_j},r_{k_j}}(\Omega)$, it turns out that, in the sense of distributions,
$$\Delta(u_{k_j}^2) = 2 \,|\nabla u_{k_j}|^2\quad\mbox{ in $B$}.$$
Therefore,
$$\int \vphi\,|\nabla u_{k_j}|^2\,dm = \frac12\int \vphi\,\Delta(u_{k_j}^2)\,dm = \frac12\int \Delta\vphi\,u_{k_j}^2\,dm.$$
By the convergence in $L^2(\R^n_{\mathrm{loc}})$ of $u_{k_j}$ to $v$, as $j\to\infty$ the integral on the right hand side converges to 
$$\frac12\int \Delta\vphi\,v^2\,dm = \int \vphi\,|\nabla v|^2\,dm,$$
which proves \rf{eqclaim193}.
By standard arguments this implies that 
\begin{equation}\label{eqlimit592}
\lim_{j\to\infty}\int \vphi\,|\nabla u_{k_j}-\nabla v|^2\,dm= 0.
\end{equation}
Indeed, we write
$$\int \vphi\,|\nabla u_{k_j}-\nabla v|^2\,dm = \int \vphi\,|\nabla u_{k_j}|^2\,dm + \int \vphi\,|\nabla v|^2\,dm - 2
\int \vphi\,\nabla u_{k_j}\cdot\nabla v\,dm.$$
By \rf{eqclaim193}, the first summand converges to $\int \vphi\,|\nabla v|^2\,dm$, and by the weak convergence the last one tends to 
$-2\int \vphi\,|\nabla v|^2\,dm$. So the integral on the left hand side tends to $0$ and \rf{eqlimit592} follows. Clearly, this
implies the required convergence of $\nabla u_{k_j}$ to $\nabla v$ in $L^2_{\mathrm{loc}}(\R^n)$. 
\end{proof}
\vv

\begin{rem}\label{remblowup}
In the preceding lemma, if we replace the assumption \rf{eqfiniteorder1} by
\begin{equation}\label{eqfiniteorder1'}
\frac{h(x_k,Ar_k)}{h(x_k,r_k)}\leq M\quad \mbox{ for all $k>0$},
\end{equation}
for some constant $A>1$, 
then we infer that functions $u_{k_j}$ introduced in \rf{equk} 
converge
locally uniformly in $B(0,A)$ and strongly in $W^{1,2}_{\mathrm{loc}}(B(0,A))$ to some function $v\in C(B(0,A))\cap W^{1,2}_{\mathrm{loc}}(B(0,A))$
which is  harmonic in $H$, vanishes in $\R^n\setminus H$, and does not vanish identically in $H$.
This is proven by similar arguments to the ones as above.
\end{rem}
\vv

The next result is proven in the appendix of \cite{CJPP}. It is an analogue (for the Kukavica--Nystr\"{o}m frequency) of the Almgren frequency dropping property proved in \cite{Naber-Valtorta} to study the critical set of harmonic functions, which essentially says that when $N(x,r)$ is far from an integer value, then $N(x,r)$ must ``drop'' a quantitative amount. Such an estimate plays an important role in the quanitative stratification results of \cite{Naber-Valtorta}, and also in our arguments to follow.

\begin{lemma}\label{lemCJPP}
Let $v\not\equiv0$ be harmonic in $B(0,R)\subset\R^n$, and suppose that $\dist(N_v(0,r),\N) =\ve>0$ for some $0<r<R$.
 Then $\partial_t N_v|_{t=r} \geq 2\ve(1-\ve)/r$. Thus, if $\dist(N_v(0,r),\N)=2\ve>0$, then $N_v(0,r)-N_v(0,r/e)\geq\ve$.
\end{lemma}
Using Lemma \ref{lemCJPP}, we conclude that a similar frequency dropping property must hold for our solution $u$, provided that $\partial \Omega$ is flat enough depending on the frequency of $u$ itself.
\begin{lemma}\label{lemfarN}
Let $x\in\Sigma$, $r_0>0$, and $1<a\leq2$ such that $B(x,a^2r)\cap\pom\subset \Sigma$. 
 For all $M>1$, $1<a\leq 2$, $\ve>0$, there exists some $\tau_0>0$ such that if:
\begin{itemize}
\item $\partial \Omega$ is $\tau_0$ Lipschitz in $B(x,4r)$, 
\vspace{1mm}
 \item $\dfrac{h(x,a^2r)}{h(x,r)} \leq M,$ and
 \vspace{1mm}
 \item $\dist\big(N_a(x,r),\,\N\big) \geq 3\ve,$
 \end{itemize}
 then $N_a(x,ar) - N_a(x,r/(ae))\geq \ve$. The constant $\tau_0$ depends on $M$, $a$, and $\ve$.
\end{lemma}

\begin{proof}
Suppose that the statement in the lemma is false for some fixed constants $M>1$, $1<a\leq 2$.
Then there exist a sequence of domains $\Omega_k\subset\R^n$, functions $u_k$ harmonic in $\Omega_k$ which vanish identically in subsets $\Sigma_k
\subset\pom_k$, points $x_k\in\Sigma_k$, and balls $B(x_k,r_k)$ with 
\begin{itemize}
\item $B(x_k, a^2 r_k) \cap \partial \Omega_k \subset \Sigma_k$, 
\vspace{1mm}
\item $\partial \Omega_k$ is $1/k$ Lipschitz in $B(x_k, 4r_k)$,
\vspace{1mm}
 \item $\dfrac{h_{u_k}(x_k,a^2r_k)}{h_{u_k}(x_k,r_k)} \leq M,$ and
 \vspace{1mm}
 \item $\dist\big(N_{a,u_k}(x_k,r_k),\,\N\big) \geq 3\ve,$
 \end{itemize}
while on the other hand we have
\begin{equation}\label{eqdisf5t}
 N_{a,u_k}(x_k,ar_k) - N_{a,u_k}(x_k,r_k/(ae))\leq \ve.
\end{equation}
By translation, dilation, and multiplication of $u_k$ by appropriate constants, we can assume that $x_k=0$, $r_k=1$, and $h_{u_k}(0,a^2)=1$, and $\Sigma_k$ is a graph with respect to the horizontal axes.
By arguments analogous to the ones in Lemma \ref{lemblowup}, there exists a subsequence $u_{k_j}$ which converges uniformly in compact subsets of $B(0,a^2)$ to another function $v$ which is continuous in $B(0,a^2)$, which is not identically $0$, is harmonic in $B(0,a^2)\cap\R^n_+$, and vanishes identically in the horizontal hyperplane through the origin. So we can extend $v$ by reflection to a function $\wt v$ harmonic in the whole ball $B(0,a^2)$. 

By the uniform convergence of $u_{k_j}$ to $v$ in compact subsets of $B(0,a^2)$, we deduce that
$$\lim_{j\to\infty}\log_a\dfrac{h_{u_k}(0, a)}{h_{u_k}(0,1)} = \log_a\dfrac{h_{v}(0, a)}{h_{v}(0,1)} = 
\log_a\dfrac{h_{\wt v}(0, a)}{h_{\wt v}(0,1)},$$
and thus
$\dist\big(N_{a,\wt v}(0,1),\,\N\big) \geq 3\ve.$
Since
$$N_{\wt v}(0,1)\leq N_{a,\wt v}(0,1)\leq N_{\wt v}(0,a),$$
by the continuity of $N_{\wt v}(0,\cdot)$, there exists exist some $s\in [1,a]$ such that 
$\dist\big(N_{\wt v}(0,s),\,\N\big) \geq 3\ve.$

Now we apply Lemma \ref{lemCJPP} to $\wt v$, and we derive
that 
\begin{equation}\label{eqprev84}
N_{\wt v}(0,a) - N_{\wt v}(0,1/e)\geq N_{\wt v}(0,s) - N_{\wt v}(0,s/e)\geq \frac32\ve.
\end{equation}
On the other hand, 
$$N_{a,\wt v}(0,a) \leq \liminf_{j\to\infty} N_{a,u_{k_j}}(x_{k_j},ar_{k_j}) \quad\text{ and }\quad   N_{a,\wt v}(0,1/(ae))=\lim_{j\to\infty} N_{a,u_{k_j}}(x_{k_j},r_{k_j}/(ae)),$$ 
where we used Fatou's lemma in the first inequality.
Then, from \rf{eqdisf5t} we deduce that
$$
 N_{\wt v}(0,a)  -  N_{\wt v}(0,1/e)\leq  N_{a,\wt v}(0,a) - N_{a,\wt v}(0,1/(ae))   
 \leq \ve,
$$
which contradicts \rf{eqprev84}.
\end{proof}

Before moving on, we need one more almost-monotonicity type result for $N_a(x, r)$, where we assume that $N_{a^2}(x,r)$ is bounded.
\begin{lemma}\label{lemperturb}
Let $x\in\Sigma$ and $r_0$ such that $B(x,2r_0)\cap\pom\subset \Sigma$. 
 For all $M>1$, $1<a\leq 2$, $0<\delta_0<1$, and all $\ve>0$, there exists some $0<r_1\leq r_0$ such that, for any $0<r\leq r_1$
 such that
$$\frac{h(x,a^2r)}{h(x,r)} \leq M,$$
it holds that
$$\log_a\frac{h(x, a s)}{h(x,s)} \leq \log_a\frac{h(x, ar)}{h(x,r)} + \ve
\quad \mbox{ for all $s\in [\delta_0 r, r].$}$$
The radius $r_1$ depends on $M$, $a$, $\delta_0$, $\ve$, and the $C^1$ character of $\pom$.
\end{lemma}

\begin{proof}
Write $s= \delta r$, with $\delta_0\leq \delta\leq1$.
For some $0<\tau <(a-1)\delta_0/4$ to be chosen below, consider the point $x'=x+\tau r\,\nu_x$, 
where $\nu_x$ stands for the inner unit normal to $\pom$ at $x$. Then $|x-x'|=\tau r$ and so
 $B(x,\delta ar)\subset B(x',(\delta a+\tau) r)$ and $B(x,\delta r)\supset B(x',(\delta-\tau) r)$. Thus,
\begin{equation}\label{eqhh16}
\frac{h(x,\delta ar)}{h(x,\delta r)} = \frac1{a^n}\,\frac{H(x,\delta ar)}{H(x,\delta r)}
\leq \frac1{a^n}\,\frac{H(x',(\delta a +\tau)r)}{H(x',(\delta -\tau)r)}
= \bigg(\frac{\delta a +\tau}{a(\delta -\tau)}\bigg)^n\,\frac{h(x',(\delta a +\tau)r)}{h(x',(\delta -\tau)r)}.
\end{equation}
Choose 
$$c_1= \frac{1+\tau}{a-\tau}.$$
From the fact that $\tau <(a-1)/4$ it follows that
$$c_1< \frac{3+a}{3a+1}<1.$$
The we write
\begin{align*}
\log \frac{h(x',(\delta a +\tau)r)}{h(x',(\delta -\tau)r)} & = \int_{(\delta -\tau)r}^{(\delta a +\tau)r} \frac{\partial_t h(x',t)}{h(x',t)}\,dt
=  2 \int_{(\delta -\tau)r}^{(\delta a +\tau)r} N(x',t)\,\frac{dt}t\\
& = 2 \int_{(\delta -\tau)r}^{c_1(\delta a +\tau)r} N(x',t)\,\frac{dt}t + 2 \int_{c_1(\delta a +\tau)r}^{(\delta a +\tau)r} N(x',t)\,\frac{dt}t = I_1 + I_2.
\end{align*}
We assume $r_1$ (depending on $\tau$) small enough so that $B(x',2r)\cap \Omega$ is star-shaped with respect to $x'$, so that
$N(x,t)$ is non-decreasing in $t$ in the interval $(0,ar)$.
By the change variables $s= (a-\tau)(\delta a +\tau)^{-1}t$ and using that $(a-\tau)^{-1}(\delta a +\tau)s\leq s$ (for $s>0$), we deduce
$$I_2  = 2 \int_{(1+\tau)r}^{(a-\tau)r} N(x',(a-\tau)^{-1}(\delta a +\tau)s)\,\frac{ds}s\leq 2 \int_{(1+\tau)r}^{(a-\tau)r} N(x',s)\,\frac{ds}s
= \log \frac{h(x',(a-\tau)r)}{h(x',(1+\tau)r)}.$$
Arguing as in \rf{eqhh16}, we deduce
$$\frac{h(x',(a-\tau)r)}{h(x',(1+\tau)r)}\leq \bigg(\frac{(1+\tau)a}{a-\tau}\bigg)^n\,\frac{h(x,ar)}{h(x,r)}.$$
Therefore,
$$I_2\leq n\log\frac{(1+\tau)a}{a-\tau} +\log \frac{h(x,ar)}{h(x,r)}.$$
%Also, from the monotonicity of $N(x',\cdot)$ we easily deduce that 
%$$\frac{h(x',(a-\tau)r)}{h(x',(1+\tau)r)}\leq \frac{h(x',2(a-\tau)r)}{h(x',2(1+\tau)r)}$$
%and then an analogous argument gives
%$$I_2\leq n\log\frac{(1+\tau)a}{a-\tau} +\log \frac{h(x,2ar)}{h(x,2r)}.$$

To estimate $I_1$ we use the fact that, for $t$ in the domain of integration, assuming $\tau$ small enough so that $a+\tau\leq a^{4/3}$ and that
$$B(x',a^{5/3}r)\subset B(x,a^2r),\qquad B(x',a^{4/3}r)\supset B(x,r).$$
Then we get
$$N(x',t) \leq N(x',(a+\tau)r) \leq \log_{a^{1/3}} \frac{h(x',a^{5/3}r)}{h(x',a^{4/3}r)}\leq \log_{a^{1/3}} \frac{h(x,a^2r)}{h(x,r)} \leq C(a)\log M.$$
Therefore,
\begin{align*}
I_1\lesssim_a \log M \,\log \frac{(1+\tau)(\delta a +\tau)}{(a-\tau)(\delta -\tau)}  &= 
\log M \,\log \bigg(1+ \frac{\tau(1+  a+ \delta +\delta a)}{(a-\tau)(\delta -\tau)}\bigg) \\
&\leq \log M \, \frac{\tau(1+  a+ \delta +\delta a)}{(a-\tau)(\delta -\tau)} \leq C(M,a,\delta_0)\,\tau,
\end{align*}
recalling that $\delta\in[\delta_0,1]$.

Gathering the estimates above, we deduce
$$\log_a\frac{h(x,as)}{h(x,s)} = \log_a\frac{h(x,\delta ar)}{h(x,\delta r)} \leq \log_a\frac{h(x,ar)}{h(x,r)} + C(M,a,\delta_0)\,\tau.$$
Choosing $\tau$ small enough so that $C(M,a,\delta_0)\,\tau\leq\ve$ and then $r_1=r_1(\tau)$ small enough, the lemma follows.
\end{proof}

Using the previous lemma, we can now conclude that bounds on $N_{a^2}(x,r)$ and $N_a(x,r)$ can propagate to arbitrarily small scales, as in the following two results.
\begin{lemma} \label{lemimportant}
Let $x\in\Sigma$ and $r>0$ such that $B(x,a^2r_0)\cap\pom\subset \Sigma$, and let $a\in (1,2]$ and $M\geq1$, $L\geq0$. For any $\ve>0$ there exists some $0<r_1\leq r_0$ such that if 
$$\frac{h(x,a^2r)}{h(x,r)} \leq M\quad \text{ and }\quad N_a (x,r) \leq L \quad \mbox{ for some $r\in (0,r_1]$,}$$
then
\begin{equation}\label{eqdobs82}
N_a(x,s) \leq L + \ve \quad \mbox{ for all $0<s\leq r$.}
\end{equation}
The radius $r_1$ depends on $a$, $M$, $L$, and the $C^1$ character of $\pom$.
\end{lemma}

\begin{proof}
Assume $\ve<1$. Then there exists some $\tau\in [\ve/2,\ve]$ such that $\dist(L+\tau,\N)\geq \ve/4$.
For contradiction, assume that there exists some $0<t<r$ such that
$$N_a (x,t)\geq L+\tau.$$
Let $s<r$ be the maximal radius such that
$$N_a(x,s) =  L+\tau.$$
Let $\wt s\in (s,r)$ be the closest radius to $s$ such that
\begin{equation}\label{eqfarguai0.5}
N_a(x,\wt s) =  L+\frac{19}{20}\tau.
\end{equation}
In this way, by continuity
\begin{equation}\label{eqfarguai1}
N_a(x,t)\in \Big[L+\frac{19}{20}\tau,\, L+\tau\Big]\quad \mbox{ for all $t\in [s,\wt s]$}
\end{equation}
and also
\begin{equation}\label{eqfarguai2}
N_a(x,t)\in \Big[L,\, L+\tau\Big]\quad \mbox{ for all $t\in [\wt s,r]$}
\end{equation}

Next we intend to apply Lemma \ref{lemperturb} with $r=\wt s$, $\ve= \tau/20$, and an arbitrary $\delta_0\in (0,1)$ to be fixed below.
To check the assumptions of the lemma, we write
$$\frac{h(x, a^2 \wt s)}{h(x,\wt s)} = \frac{h(x, a \wt s)}{h(x,\wt s)}\,\frac{h(x, a^2 \wt s)}{h(x,a\wt s)}.$$
The first factor on the right hand side is bounded by some constant depending on $L$, by \rf{eqfarguai0.5}. In case that $a\wt s\geq r$, the second factor satisfies
$$\frac{h(x, a^2 \wt s)}{h(x,a\wt s)} \leq \frac{h(x, a^2 \wt s)}{h(x,r)}\leq \frac{h(x, a^2 r)}{h(x,r)}\leq M.$$
In case that $a\wt s < r$, by \rf{eqfarguai2} the second term is also bounded by constant depending on $L$.

The above discussion ensures that we can apply Lemma \ref{lemperturb} to derive that
$$N_a(x,t) \leq N_a(x,\wt s) + \frac\tau{30}
\quad \mbox{ for all $t\in [\delta_0 \wt s, \wt s]$},$$
assuming $0<r\leq r_1$, with $r_1=r_1(\tau,a)$ small enough.
Since 
$$N_a(x,s) =  N_a(x,\wt s) + \frac\tau{20},
$$
we infer that $$s < \delta_0\wt s.$$ 
We claim that this contradicts Lemma \ref{lemfarN} (with $r=\wt s/a$ in that lemma). Indeed, choose $\delta_0 = 1/(a^2e)$ and let $t=\wt s/(a^2e)$.
Then $t\in [s,\wt s]$ and, by \rf{eqfarguai1},
\begin{equation}\label{eqlio0}
\big|N_a(x,\wt s) - N_a(x,\wt s/(a^2e))\big|= \big|N_a(x,\wt s) - N_a(x,t)\big|\leq \frac\tau{20}\leq \frac\ve{20}.
\end{equation}
Also, recalling that $\dist(L+\tau,\N)> \ve/4$,
and again by by \rf{eqfarguai1} (now with $\wt s/a$ in place of $t$),
 we obtain
\begin{align}\label{eqlio1}
\dist\big(N_a(x,\wt s/a), \N\big) & \geq \dist\big(N_a(x,s), \N\big) - 
\big|N_a(x,\wt s/a) - N_a(x,s)\big|\nonumber\\
& \geq \dist(L+\tau,\,\N) - \frac\tau{20} \geq \frac\ve4 -\frac\ve{20}=\frac{\ve}{5}>\frac{3\ve}{20}.
\end{align}
By analogous arguments,
\begin{equation}\label{eqlio2}
\frac12\log_a\frac{h(x,a\wt s)}{h((x,\wt s/a)} = N_a(x,\wt s) + N_a(x,\wt s/a)\in [2L,2L+2\tau].
\end{equation}
The  estimates \rf{eqlio1} and \rf{eqlio2} ensure that the assumptions of Lemma \ref{lemfarN} hold if $r_1$ is small enough so that ${\rm Lip}(\pom\cap B(x,a^2r_1))\leq\tau_0$. However, this contradicts \rf{eqlio0}.
\end{proof}
\vv

\begin{lemma} \label{lemfac1}
Let $x\in\Sigma$ and $r>0$ such that $B(x,ar)\cap\pom\subset \Sigma$. Then the following estimates hold:
\begin{equation}\label{equadiff1}
\partial_r N(x,r)\geq - \frac{C_4}r\,(N(x,r)+1)^2
\end{equation}
and
\begin{equation}\label{equadiff2}
|\partial_r N(x,r)|\lesssim_a \frac{h(x,ar)}{r\,h(x,r)}.
\end{equation}

%Also, for any $a>1$,
%$$\bigg|\partial_r \bigg(\frac{h(x,ar)}{h(x,r)}\bigg)\bigg| \lesssim_a\frac{h(x,2ar)^{3/2}}{r\,h(x,r)^{3/2}}.$$
\end{lemma}

\begin{proof}
Write $N$, $H$, and $I$ instead of $N(x,r)$, $H(x,r)$, and $I(x,r)$. Denote also 
$$D=D(x,r) = \int_{B(x,r)}|\nabla u|^2\,dm.$$
Then, by the identities \rf{eqdrH} and \rf{eqdrI}, we have
$$N=\frac I{2H},\qquad \partial_rI = 2rD,\qquad r\partial_rH = (n H+I) = (n+2N)H.$$
Therefore,
\begin{equation}\label{eqdiff3}
2r\partial_rN
=\frac{r\partial_rI}H-\frac{rI\partial_rH}{H^2}
=\frac{2r^2D}{H}-2N(n+2N)\geq -2N(n+2N).
\end{equation}
Therefore,
$$r\partial_rN
\geq -N(n+2N),$$
which yields \rf{equadiff1}.

From the identity \rf{eqdiff3}, we also get
$$
|2r\partial_rN|\leq \frac{2r^2D}{H} + 2nN + 2 N^2
\leq \frac{(2+2n)\,r^2D}{H} + 2 N^2
.$$
By \rf{eqIparts} and Cauchy-Schwarz, we have
$$I = 2\int_{B(x,r)} u \nabla u \cdot (y-x) \; dy 
\leq 2 r\,H^{1/2} D^{1/2}.$$
Hence
$$N^2 = \frac{I^2}{4H^2} \leq \frac{4 r^2\,H\,D}{4H^2} = \frac{r^2D}H.$$
Putting altogether and using Caccioppoli, we obtain
$$|r\partial_rN| 
\leq \frac{(1+n)\,r^2D}{H} +  N^2\leq \frac{(2+n)\,r^2D}{H}\lesssim_a \frac{h(x,ar)}{h(x,r)}.$$
\end{proof}

With all of our estimates in hand, we move to the proofs of our two first theorems.

\begin{proof}[\bf Proof of Theorem \ref{teo1}]
{\bf (a) $\Rightarrow$ (b).} Suppose that (b) fails. That is, there exists some 
 $1<a\leq 2$ such that $\ds\liminf_{r\to 0} \frac{h(x,ar)}{h(x,r)} < \infty$.
Consider a sequence of radii $r_k\to0$ such that 
$$\limsup_{k\to \infty} \frac{h(x,ar_k)}{h(x,r_k)} =: M_x<\infty.$$
By Lemma \ref{lemimportant} with $r=r_k$ and $a$ replaced by $a^{1/2}$, using the trivial estimate 
$$\frac{h(x,a^{1/2}r_k)}{h(x,r_k)}\lesssim \frac{h(x,ar_k)}{h(x,r_k)},$$
we deduce that
$$\frac{h(x,a^{1/2}s)}{h(x,s)} \leq C\quad \mbox{ for all $0<s\leq r_k$,}$$
assuming $r_k$ small enough.
Iterating, this implies that, for all $j\geq1$,
$$
\frac{h(x,a^{j/2}s)}{h(x,s)} \leq C_j'$$
for $s$ small enough (depending on $j$). Taking $j$ such that $a^{j/2}\geq 2$, we
deduce that 
$$\frac{h(x,2s)}{h(x,s)} \leq C''$$
for $s$ small enough, which contradicts (a).
\vv

%\noindent
%{\bf (b) $\Rightarrow$ (a).}
%This is immediate.

%\vv
\noindent
{\bf (b) $\Rightarrow$ (c).}
Suppose that (c) does not hold. That is, there is a
a sequence of radii $r_k\to0$ such that 
\begin{equation}\label{eqNrk6}
\limsup_{k\to \infty} N(x,r_k) <\infty.
\end{equation}

We claim that if $N(x,r)\leq N_0$ for some $r>0$ such that $\bar B(x,r)\cap\pom\subset \Sigma$, then there there exists some constant $1/2\leq\gamma<1$ depending on $N_0$ such that
\begin{equation}\label{eqclaim495}
N(x,s)\leq 2(N_0+1)\quad\mbox{ for $\gamma r\leq s\leq r$}.
\end{equation}
This follows easily from the differential inequality \rf{equadiff1}, which asserts that
$$\frac{\partial_t N(x,t)}{(N(x,t)+1)^2}\geq \frac{-C_4}t$$
for any $0<t\leq r$. To see this, we integrate the preceding inequality between  $s$ and $r$, for $\gamma r\leq s\leq r$ with $\gamma$ to be determined below. Then we get
$$\frac1{N(x,s)} - \frac1{N(x,r)} = \int_{s}^r \frac{\partial_t N(x,t)}{(N(x,t)+1)^2}\,dt \geq - C_4\int_{s}^r \frac{dt}t = -C_4\,\log \frac rs \geq -C_4\,\log(\gamma^{-1}).$$
Denote $\ve= C_4\,\log (\gamma^{-1})$, and take $\gamma\in (1/2,1)$ close enough to $1$ so that 
$$0<\ve\leq \frac1{2(N_0+1)}.$$
Then we deduce that
$$\frac1{N(x,s)}\geq   \frac1{N(x,r)} -C_4\,\log (\gamma^{-1})\geq \frac1{N_0+1} - \frac1{2(N_0+1)} = \frac1{2(N_0+1)},$$
which gives \rf{eqclaim495}.

Denote 
$$N_1= \limsup_{k\to \infty} N(x,r_k),$$
so that $N(x,r_k)\leq 2N_1$ for $k$ large enough.
From \rf{eqclaim495}, we derive
$$\log\frac{h(x,r_k)}{h(x,\gamma r_k)} =2\int_{\gamma r_k}^{r_k} N(x,s)\,\frac{ds}s\leq 4\,(2N_1+1)\,\log{\gamma^{-1}}
.$$
Together with \rf{eqNrk6}, this implies that
$$
\limsup_{k\to \infty}\frac{h(x,r_k)}{h(x,\gamma r_k)} \leq C(N_1,\gamma),$$
and thus 
$$\liminf_{r\to0}\frac{h(x,\gamma^{-1}r)}{h(x,r)} \neq \infty,$$
and so (b) does not hold for $a=\gamma^{-1}$.

\vv
\noindent
{\bf (c) $\Rightarrow$ (a).} 
For $r>0$ such that $\bar B(x,2r)\cap\pom\subset \Sigma$, we have
$$\log\frac{h(x,2r)}{h(x,r)} =2\int_{r}^{2r} N(x,s)\,\frac{ds}s = 2\int_{1}^{2} N(x,rt)\,\frac{dt}t
.$$
Since $N(x,rt)\to\infty$ as $r\to0$ for any $t$, by Fatou's lemma we deduce that $\int_{1}^{2} N(x,rt)\,\frac{dt}t\to\infty$ as $r\to0$.
Thus, 
$$\lim_{r\to0}\log\frac{h(x,2r)}{h(x,r)} =\infty.$$
\end{proof}
\vv

\begin{proof}[\bf Proof of Theorem \ref{teo2}]
Let $x\in\Sigma$ be such that it has finite order of vanishing for $u$. Let $a>1$ be of the form $a=a(d)=2^{2^{-d}}$ for some
$d\geq 0$. The existence of
\begin{equation}\label{eqlim491**}
\lim_{r\to0} N_a(x,r)
\end{equation}
 is an easy consequence of Lemma \ref{lemimportant}.
 Indeed, notice that
 $$0\leq 2\liminf_{r\to0} N_a(x,r)=\liminf_{r\to0} \log_a\frac{h(x,ar)}{h(x,r)}<\infty.$$
 Then,  for any $\ve>0$, by Lemma \ref{lemimportant} it holds that
$$\limsup_{r\to0}N_a(x,r)\leq \liminf_{r\to0} N_a(x,r) +\ve.$$
So 
$$\limsup_{r\to0} N_a(x,r)= \liminf_{r\to0} N_a(x,r)$$
and the limit exists.

Next we claim that the limit in \rf{eqlim491**} is independent of the value of $d$ (recall that $a=a(d) = 2^{2^{-d}}$). To this end,
using \rf{eqn:switch_a_eq} with $k^2$, we write
$$N_{2^{2^{-d}}}(x,r) = \frac12 \big(N_{2^{2^{-d-1}}}(x,r) + N_{2^{2^{-d-1}}} (x,2^{2^{-d-1}}r)\big).$$
Letting $r\to0$, we deduce that
 $$\lim_{r\to0}N_a(x,r)= \lim_{r\to0}N_{a^{1/2}}(x,r).$$
Iterating, the claim follows.

Now we will prove that the limit defining $N(x,0)$ exists and that
$$N(x,0) = \frac12\,\lim_{r\to0}\log_a\frac{h(x,ar)}{h(x,r)}.$$
To this end, recalling that $N(x,t) = \frac t2\,\partial_t \log h(x,t)$,  for any $r>0$ we write 
$$\frac1{\log a} \int_r^{ar} N(x,t)\,\frac{dt}t = \frac1{2\log a}
\int_r^{ar} \partial_t \log h(x,t)\,dt = \frac1{2}\,\log_a\frac{h(x,ar)}{h(x,r)}.$$
Thus,
\begin{equation}\label{eqdif8bn}
\bigg|N(x,r) - \frac1{2}\,\log_a\frac{h(x,ar)}{h(x,r)}\bigg| \leq 
\frac1{\log a} \int_r^{ar} |N(x,r) -N(x,t)|\,\frac{dt}t.
\end{equation}
From Lemma \ref{lemfac1}, 
denoting 
$$D_x= \limsup_{r\to0}\frac{h(x,2r)}{h(x,r)},$$
we infer that, for $r$ small enough and $t\in [r,ar]$,
$$|N(x,r) -N(x,t)| \leq \sup_{s\in[ar,r]} |\partial_s N(x,s)|\,|a-1| r\lesssim D_x \,|a-1|.$$
Therefore, 
$$\bigg|N(x,r) - \frac1{2}\,\log_a\frac{h(x,ar)}{h(x,r)}\bigg| \lesssim D_x \,|a-1|$$
for any radius $r$ small enough. Since we can choose $a=2^{2^{-k}}>1$ arbitrarily close to $1$ and and the limit \rf{eqlim491**} exists and is independent of $k$, it easily follows  that 
$N(x,0)=\lim_{r\to0} N(x,r)$ exists.
\vv

To show that $N(x,0)$ is a positive natural number, we take a blowup function at $x$. 
From the fact that $\limsup_{r\to0} \frac{h(x,2r)}{h(x,r)}<\infty$, it easily follows that any blowup function at $x$ 
is harmonic in an open half-space $H\subset \R^n$ whose boundary contains the origin, it is continuous in $\R^n$, and it vanishes identically in $\R^n\setminus H$.

Consider a sequence $u_{r_k}$ of functions as in \rf{equk}, with $r_k\to0$, converging to a function $v:\R^n\to\R$ continuous in $\R^n$, harmonic in an open half-space $H\subset \R^n$ whose boundary contains the origin, continuous in $\R^n$, and  vanishing identically in $\R^n\setminus H$. Observe that $N(x,0)=\frac12\log_2 d$, with
$$d:= \lim_{k\to\infty} \frac{h(x,2r_k)}{h(x,r_k)} = \lim_{k\to\infty} \frac{h_{u_k}(0,2)}{h_{u_k}(0,1)} = \frac{h_{v}(0,2)}{h_{v}(0,1)}.$$
Also, 
$$d=\lim_{k\to\infty} \frac{h(x,r_k/2)}{h(x,r_k/4)} = \lim_{k\to\infty} \frac{h_{u_k}(0,1/2)}{h_{u_k}(0,1/4)} = \frac{h_{v}(0,1/2)}{h_{v}(0,1/4)}.$$

Next consider the function $\wt v$ which equals $v$ on $H$ and is extended to $\R^n\setminus H$ by reflection, so that $v$ is harmonic in the whole $\R^n$. Since $h_{\wt v}(0,r) = \frac12 h_{v}(0,r)$ for any radius $r$, we deduce that
$$\frac{h_{\wt v}(0,2)}{h_{\wt v}(0,1)} = \frac{h_{\wt v}(0,1/2)}{h_{\wt v}(0,1/4)}.$$
Hence,
$$2\,N_{\wt v}(x,1) \leq \log_2 \frac{h_{\wt v}(0,2)}{h_{\wt v}(0,1)} = \log_2\frac{h_{\wt v}(0,1/2)}{h_{\wt v}(0,1/4)} \leq
2\,N_{\wt v}(x,1/2).$$
Since the frequency $N_{\wt v}(x,r)$ is non-decreasing in $r$ for any harmonic function $\wt v$ in $\R^n$, it holds that $N_{\wt v}(x,1) =N_{\wt v}(x,1/2)$.
It is well know that if
$N_{\wt v}(x,r) = N_{\wt v}(x,s)$
for two different values $r$ and $s$, then $\wt v$ is a homogeneous harmonic polynomial of degree $m= N_{\wt v}(x,r)$ (which is independent of $r$ in this case). Since $\wt v$ vanishes at the origin and $\wt v\neq 0$, we deduce that $m\geq1$.

\vv

In remains to prove the statement (b) of the theorem.
Assume first that $u$ does not change sign in a sufficiently small neighborhood $U_x$ of $x$ in $\Omega$. Suppose for example that
$u>0$ in $U_x$. By the boundary Harnack principle, $u$ is comparable to the Green function of $\Omega$ with pole sufficiently far away from $U_x$. We also deduce that any blowup limit $v$ of $u$ at $x$ is a homogeneous harmonic polynomial which is positive in a half-space $H$ and vanishes in $\partial H$, with $0\in\partial H$. Suppose for instance that $H=\{y_n>0\}$.
It is well known that then the function $v$ is of the form $v(y)= c\,y_n$, for some $c>0$. So $N(x,0)=1$.

Suppose now that $u$ changes its sign in any neighborhood of $x$. Aiming for a contradiction, suppose that $N(x,0)=1$, and so
$$\lim_{r\to0} \frac{h(x,2r)}{h(x,r)} = 4.$$
For some small $\ve\in (0,1/10)$ to be chosen below, take $r_0>0$ small enough so that
$$\frac{h(x,2r_0)}{h(x,r_0)} \leq 4+\ve\quad \mbox{ for $0<r\leq r_0$.}$$
We deduce then that for any $y\in \Sigma\cap B(x,\gamma r)$, with $\gamma\leq 1/2$ and $0<r\leq r_0$,
\begin{align*}
\frac{h(y,(2-\gamma)r)}{h(y,(1+\gamma)r)} &= \bigg(\frac{1+\gamma}{2-\gamma}\bigg)^{n}\, \frac{H(x,(2+\gamma)r)}{H(x,(1-\gamma)r)} \\
& \leq \bigg(\frac{1+\gamma}{2-\gamma}\bigg)^{n}\, \frac{H(x,2r)}{H(x,r)}
= \bigg(\frac{2(1+\gamma)}{2-\gamma}\bigg)^{n}\, \frac{h(x,2r)}{h(x,r)} \leq (4+\ve)\bigg(\frac{2(1+\gamma)}{2-\gamma}\bigg)^{n}
.
\end{align*} 
So, for $\gamma$ small enough depending on $\ve$,
$$\frac{h(y,(2-\gamma)r)}{h(y,(1+\gamma)r)}\leq 4+2\ve.$$
By similar arguments,
$$\frac{h(y,4(2-\gamma)r)}{h(y,(2-\gamma)r/2)}\lesssim \frac{h(x,8r)}{h(x,r/4)}<\infty.$$
From Lemma \ref{lemimportant}, then  we deduce that, for some $0<r_1\leq r_0$ small enough
$$\frac{h(y,(2-\gamma)s)}{h(y,(1+\gamma)s)}\leq 4+3\ve\quad \mbox{ for all $y\in \pom\cap B(x,\gamma r_0)$, $0<s\leq r_1$,}$$
assuming $\gamma$ also small enough.

Take a sequence of points $z_k\in \Omega\cap B(x,\gamma r_0/2)$ such that $|z_k-x|\leq \gamma 2^{-k}r_0$ with $u(z_k)=0$. Let $y_k\in\pom$ be the closest point to $z_k$, so that $s_k:=|z_k-y_k|\leq |z_k-x|\leq \gamma 2^{-k}r_0$ and 
$$|y_k-x|\leq |y_k-z_k| + |z_k-x|\leq \gamma2^{-k+1}r_0\leq \frac\gamma2\,r_0,$$
for $k\geq2$.
Then, 
\begin{equation}\label{eqlim82p}
\frac{h(y_k,(2-\gamma)s)}{h(y_k,(1+\gamma)s)}\leq 4+3\ve\quad \mbox{ for all $0<s\leq r_1$.}
\end{equation}
In particular, this holds for $s_k$  for $k$ large enough so that $\gamma 2^{-k}r_0\leq r_1$.

Consider the function $u_k$ defined by
$$u_k(z)= \frac1{h(y_k,s_k)} \,u\Big(\frac{z-y_k}{s_k}\Big).$$
By Lemma \ref{lemblowup}, up to replacing $\{u_k\}_k$ by a subsequence, we can assume that $u_k$ converges locally uniformly and strongly in $W_{\mathrm{loc}}^{1,2}(\R^n)$ to a function 
$v\in C(\R^n)$, harmonic in a half-space $H$, with $v=0$ on $\partial H$, and so that $0\in \partial H$, so that $v$ is not identically $0$.
We may also assume that the points $(z_k-x)/s_k$ converge to some point $z\in H$ such that $|z|=\dist(z,\partial H) =1$, with
$v(z)=0$. 
From the strong convergence in $W_{\mathrm{loc}}^{1,2}(\R^n)$ and from \rf{eqlim82p} we deduce that, for any $r>0$,
$$\frac{h_v(0,(2-\gamma)r)}{h_v(0,(1+\gamma)r)}= \lim_{k\to\infty} \frac{h_{u_k}(0,(2-\gamma)r)}{h_{u_k}(0,(1+\gamma)r)}
=\lim_{k\to\infty} \frac{h_{u}(y_k,(2-\gamma)r s_k)}{h_{u}(y_k,(1+\gamma)r s_k)}
\leq 4+3\ve.$$
We extend $v$ to $\R^n\setminus H$ by reflection. From the above condition it follows that $v$ has a subquadratic growth at infinity.
This implies that $v$ is polynomial of degree at most $1$. Since $v$ vanishes at $\partial H$ and at $x\not\in H$, this implies that $v$ vanishes identically in $\R^n$, which is a contradiction.
\end{proof}

\vv

% ********************************************************************************************
\section{The Main Lemma}\label{sec:main}

Our goal in this section is to show a certain (multiplicative) dropping property for the Kukavica--Nystr\"{o}m frequency function $N(x,r)$ for points $x \in \Sigma$. This property is most conveniently stated for a \emph{maximal frequency function} $N^*_a$ defined on a family of dyadic cubes on the boundary $\partial \Omega$. This requires defining these cubes and $N^*_a$ first.

\subsection{Boundary cubes and maximal frequency function}

In this section, we will always assume \eqref{assmpt} and $\Sigma \subset \partial \Omega$ is contained in the graph of a sufficiently flat $C^1$ function. Namely, (after rotating $\partial \Omega$) we assume there exists a $C^1$ function $f: \R^{n-1} \ra \R$ satisfying $\|\nabla f\|_\infty\leq \tau$, so that if $\Gamma$ denotes the graph of $f$, then we have $\Sigma \subset \Gamma$ and $\Omega$ is locally the region above $\Gamma$ near points in $\Sigma$. Here $\tau >0 $ is a very small parameter which will be determined below.

We identify $\R^{n-1}$ with $\R^{n-1}\times\{0\}$ and consider the lattice of dyadic cubes in $\R^{n-1}$ denoted by $\DD_{\R^{n-1}}$. We consider the projection $\Pi$ from $\R^{n-1}$ to $\Gamma$, orthogonal to $\R^{n-1}$, and the projected dyadic lattice $\DD_\Gamma=\Pi(\DD_{\R^{n-1}})$ consisting of subsets of $\Gamma$. We denote by $\DD_\Sigma$ the subfamily of the cubes $Q \in \DD_\Gamma$ for which $128 Q \subset \Sigma \subset \partial \Omega $, where the dilation $\lambda Q$ is simply defined by $\Pi(\lambda \tilde{Q})$ where $\Pi(\tilde{Q}) = Q$. Similarly, we define for $k \ge 0$,
\begin{align*}
	\DD_{\Sigma, k}(Q) \coloneqq \{ \Pi(P) \; : \; P \in \DD_{\R^{n-1}, k}( \Pi^{-1}(Q)  )   \}
\end{align*} 
to be the $2^{k(n-1)}$ dyadic subcubes of $Q$ inside $\Sigma$, and $\DD_{\Sigma}(Q) \coloneqq \cup_{k \ge 0} \DD_{\Sigma, k}(P)$.

For any cube $Q\in \DD_\Sigma$, and $a>1$, we define the maximal frequency function
$$N_a^*(Q) = \sup\{N_a(x,r):\,x\in Q,\, 16\ell(Q)\leq r\leq 32\ell(Q)\}.$$
In the case $a=2$, we also write $N^*(Q)$ instead of $N_2^*(Q)$. The cautious reader will note that our definition of $N_{a}^*(Q)$ differs from that of \cite{LMNN}, since we only consider the frequency for $x \in Q \subset \partial \Omega$, but it has similar monotonicity properties. In particular, as a consequence of Corollary \ref{cor:almost_monotone}, we have the following almost-monotonicity result.

\begin{lemma}[Doubling of $N_{a}^*(Q)$]\label{lem:almost_monotonicity}
	For each $\ve > 0$, $1 < a \le 2$, and $k \ge 1$, there exists some $\tau_0 \in (0,1)$ depending just on $\ve$, $a$, $k$, and the dimension $n$ so that the following holds. 
	If $\Omega$, $\Sigma$, and $u$ are as above, with $\tau < \tau_0$, then for  $Q\in\DD_\Sigma$, and any $P \in \mathcal{D}_{\Sigma,k}(Q)$, we have that 
	\begin{align}\label{eqn:almost_monotonicity}
		N_{a}^*(P) \le (1 + \ve) N_{a}^*(Q).
	\end{align}
\end{lemma}
\vv

Below we will also need the following result, which follows easily from Lemma \ref{lemimportant}. In the case $a=2$, this is essentially proven in \cite{CJPP}, by arguments somewhat similar to the ones for
Lemma \ref{lemimportant} above. The key point in the conclusion is  that the subcubes $P$ are arbitrarily small.

\begin{lemma}\label{lemCJPP2}
	For every $1<a\le2$ and $N_0>1$, there exists some  $\tau_0=\tau_0(N_0,a)\in (0,1)$ small enough so that the following holds.
	Let $\Omega$, $\Sigma$, and $u$ be as above, with $\tau\leq \tau_0$, and suppose that $Q\in\DD_\Sigma$ is such that $N_a^*(Q)\leq N_0$.
	Then $$N_a^*(P)\leq 4N_0\quad \mbox{ for any $P\in\DD_\Sigma(Q)$.}$$
\end{lemma}

\vv

The previous lemmas tell us that the frequency $N_a^*$ cannot grow too much as one passes from a cube $Q \in \DD_\Sigma$ to its subcubes $P \in \DD_{k, \Sigma}(Q)$, but to prove Theorem \ref{teoMinkowski}, we need a quantitative result showing that for many such $P$, the frequency $N_a^*$ must decrease multiplicatively, as in the following.

For some constants $\delta \in (0,1)$, $a>1$, and $k>10$ to be fixed below and a cube $Q\in\DD_\Sigma$ such that $N^*_a(Q)\geq N_0$, we consider the following  family of ``bad cubes'' for $Q$:
$$\cB_\delta(Q) =\big\{P\in\DD_{\Sigma,k}(Q): N_a^*(P) \geq (1-\delta) N_a^*(Q)\big\}.$$
In case that $N_a^*(Q)\leq N_0$, we write $\cB_\delta(Q)=\varnothing$.
We also write, in any case,
$$\cG_\delta(Q) = \DD_{\Sigma,k}(Q)\setminus \cB_\delta(Q).$$
Notice that the definition of $\cB_\delta(Q)$ and $\cG_\delta(Q)$ also depends on $k$ and $a$ although this is not specified in the notation. The main objective of this section consists in proving that the collection of bad cubes look at most $(n-2+\eta)$--dimensional:

\begin{mlemma}[Main tool]\label{cor:main_tool}
	Fix any $\eta> 0$. Then there exists $k_0, N_0 > 1$ large and $a-1, \delta >0$ small so that for each $k \ge k_0$, there is some $\tau_0 \in (0,1)$ depending on all of the previous parameters so that the following holds.	
	Let $\Omega$, $\Sigma$, and $u$ be as above, with $\tau < \tau_0$, and let $Q\in\DD_\Sigma$ be such that $N_a^*(Q) \ge N_0$. Then,  $$\#\cB_\delta(Q) \leq 2^{k(n-2+\eta)}.$$
\end{mlemma}

In each of the closely related works \cite{Tolsa-CPAM, LMNN, CJPP, Gallegos}, some analogue of Main Lemma \ref{cor:main_tool} appears, but with $\eta \in (0,1)$ sufficiently close to $1$. One of the main contributions of this paper is a new argument which allows one to prove this lemma for $\eta$ arbitrarily small. We remark that the dimensional threshold $(n-2)$ is necessarily the correct one, even in the interior: for each $N \in \N$, the harmonic function $u(x,y,z) = \Re (x+iy)^{N}$ in $\R^3$ has frequency identically equal to $N$ along the line $(x,y) = 0$. To extend this result to a harmonic function vanishing at the boundary of a $C^1$ domain, one instead considers $u(x,y,z) = \Re (x+iy)^{N-1} z$ in the upper half space $\{(x,y,z) : z > 0\}$.

We prove Main Lemma \ref{cor:main_tool} via a boundary simplex lemma, which is inspired by the simplex lemma in \cite{Logunov1}. Since this is an important part of the paper, let us summarize the main idea below.

{

	Roughly speaking the simplex lemma of \cite{Logunov1} says that if $u$ is a non-trivial harmonic function in a large ball $B(0,R)$, and if $\Delta \subset B(0,1) \subset \R^n$ is a non-degenerate simplex with vertices $x_1, \dotsc, x_{n+1}$, then $N(x_i,1) \ge N \gg 1 $ for each $1 \le i \le n+1$ implies that $N(x_\Delta, R/2) > (1+c)N$, where $x_\Delta$ is the barycenter of $\Delta$. Here, the constants $c > 0$ and $R >1 $ depend on the non-degeneracy of $\Delta$. Stated in another way, if $N \gg 1$, and we know that $u$ is a harmonic function for which $N(x,R-1) \le N$ for all $x \in B(0,1)$, the set of ``bad'' points $x \in B(0,1)$ where $N(x, 1) \ge (1-c)N$ cannot form a non-degenerate simplex, and therefore, must be contained in a small neighborhood of a hyperplane.
	
	The proof of the simplex lemma is remarkably short, and one interpretation of the idea which may be useful to the reader is as follows. Suppose that $u \not \equiv 0$ is harmonic in $B(0,2)$, and suppose that $y \in \partial B(0,1)$ is a point for which 
	\begin{align*}
		\int_{B(y, 1/8)} u^2 \ge c \int_{B(0,1)} u^2 \text{ and } N(y,1/8) \ge N \gg 1.
	\end{align*}
	The definition of the frequency function at $y$ and the containment $B(y, 1/2) \subset B(0,2)$ gives that 
	\begin{align*}
		\fint_{B(0,2)} u^2 \ge \tilde{c} \fint_{B(y,1/2)} u^2 \ge \tilde{c} 4^{2N} \fint_{B(y,1/8)} u^2  \ge c \tilde{c} 4^{2N} \fint_{B(0,1)} u^2,
	\end{align*}
	and so we conclude (using our conventions for the frequencies $N$ and $N_a$)
	\begin{align*}
		N_2(0,1) = \frac{1}{2} \log_2 \left ( \frac{ \fint_{B(0,2)} u^2  }{ \fint_{B(0,1)} u^2  }    \right ) \ge 2N - C,
	\end{align*}
	Of course, reversing the inequalities and taking $N = N(y, 1/8)$, we conclude that $N(y,1/8) \le (N_2(0,1)+ C )/2$, so that if $N_2(0,1)$ is large enough, we have shown that the frequency function decreases \emph{towards the direction where $u^2 dx|_{B(0,1)}$ has sufficient mass}. This principle can be exploited in the so-called simplex lemma by using the simple geometric fact that points very far from a non-degenerate simplex $\Delta$ are always closer to some vertex of $\Delta$ than they are to its barycenter: see Lemma \ref{lem:simplex_geom}.
	
	Of course the analogous statement fails for a non-degenerate simplex of one dimension lower, $\Delta \subset \R^{n-1} \times \{0\} \subset \R^n$, simply because points $y$ which project orthogonally onto the barycenter will fail this property. However, this is the only such obstruction (see Corollary \ref{cor:triangle_vertices}), and thus one can hope to reuse some ideas of the simplex lemma for non-degenerate simplices of one dimension less, $\Delta \subset \R^{n-1} \times \{0\} \subset \R^n$, provided that we know that for our solution $u$ with locally zero Dirichlet data, one can identify (geometrically) where some of the mass of the measure $u^2 \, dx|_{B(0,1)}$ lives. We cannot do this in all points and scales, but we can under the assumption that the frequency for $u$ is approximate constant along a large range of scales. See Lemma \ref{lem:mass_close}, which is in some sense the main tool to prove the boundary simplex lemma, Lemma \ref{lem:triangle_pinching}. Once we identify this mass geometrically, the proof of our simplex lemma (in one dimension less) is essentially that same proof that works for the usual simplex lemma of \cite{Logunov1}.
	
}

\subsection{The boundary simplex lemma}

First, we shall need a few geometric facts. The first result that follows is a slight generalization of the properties of simplices used in the simplex lemma of \cite{Logunov1}. The only reason we introduce convex polytopes (as opposed to just considering simplices) is that it shall be useful in estimating the size of certain subsets of dyadic cubes. See Lemma \ref{lem:thin_sets}.

\begin{lemma}\label{lem:simplex_geom}
	Let $x_1, x_2, \dots, x_{m} \in B(0,1)$ for $m \ge n+1$ be the vertices of a convex polytope $\Delta \subset \R^n$, and let $x \in \Delta$ be a point so that $B(x, \delta) \subset \Delta$ for some $\delta \in (0,1)$. Then for any radius $R \ge 4n/\delta$, we have that for each $y \in \partial B(x,R)$, 
	\begin{align*}
		\min_{1 \le i \le m} \frac{\abs{ x_i - y}}{R} \le \left( 1 - \delta/R   \right)^{1/2}. 
	\end{align*} 
\end{lemma}
\begin{proof}
	Consider $x \in \Delta$ and $R  \ge 4n/\delta$ as in the statement of the Lemma, and notice that upon rotating the geometry and shifting $x$ to the origin, it suffices to consider the case that $x = 0$ and $B(0,\delta) \subset \Delta \subset B(0,1 + \delta)$, and $y \in \partial B(0,R)$ is the vector $y = R e_1$. Since $B(0, \delta ) \subset \Delta$, there is some vertex $x_i$ of $\Delta$ for which 
	\begin{align*}
		x_i = \sum_{j=1}^n a_j e_j
	\end{align*}
	with $a_1 \ge \delta$ and $a_j \le 2$ for all $1 \le j \le n$. In particular, we see that 
	\begin{align*}
		\abs{ x_i - y }^2 = (R - a_1  )^2 +\sum_{j=2}^n a_j^2  \le (R- \delta)^2 + 4(n-1) = R^2 -2 \delta R + 4n.
	\end{align*}
	Since $R \ge 4n/\delta$, we conclude that $\abs{x_i-y}^2/R^2 \le 1 - \delta/R$ as desired.
\end{proof}
Lifting the points from the previous Lemma to one dimension higher yields the following. We use here and in the future the notation $\pi_{\R^{n-1}} : \R^n \ra \R^{n-1}$ to denote the projection onto the first $(n-1)$ coordinates.

\begin{lemma}\label{cor:triangle_vertices}
	Let $x_1, x_2, \dots, x_{m} \in B(0,1) \subset \R^{n}$ for $m \ge n$ be the vertices of a convex polytope $\Delta \subset \R^{n-1} \times \{0\}$, and let $x \in \Delta$ be a point so that $B(x, \delta ) \cap (\R^{n-1} \times \{0\}) \subset \Delta$ for some $\delta \in (0,1)$. Then for any radius $R \ge 5n/\delta$, we have that for each $y \in \partial B(x,R)$ for which $\abs{\pi_{\R^{n-1}}(y)} > 5n/\delta$, 
	\begin{align*}
		\min_{1 \le i \le n } \frac{ \abs{x_i-y}  }{R} \le (1 - \delta \abs{ x - \pi_{\R^{n-1}}(y)  }  /R^2)^{1/2}
	\end{align*}
\end{lemma}

\begin{proof}
	Abusing notation, we write $x = \pi_{\R^{n-1}}(x)$ and similarly for the $x_i$, where $\pi_{\R^{n-1}}$ is the projection onto the first $(n-1)$ coordinates. Let $y$ be such a point on $\partial B(x,R)$ with $\abs{\pi_{\R^{n-1}}(y)} > 5n/\delta$. Then by setting $\rho = \abs{  x - \pi_{\R^{n-1}}(y)   }$, we have that $\rho \ge 4n/\delta$, and thus we may apply the previous Lemma to conclude 
	\begin{align*}
		\min_i \abs{x_i -y }^2  & = \min_i \abs{x_i - \pi_{\R^{n-1}}(y)}^2 + (y \cdot e_n)^2  \\
		& \le (1 - \delta/\rho) \abs{x - \pi_{\R^{n-1}}(y)}^2 + (y \cdot e_n)^2  \\
		& = \abs{x - y}^2 - (\delta / \rho)\rho^2   = R^2 - \delta \rho ,
	\end{align*}
	and thus we conclude that 
	\begin{align*}
		\min_i \frac{ \abs{x_i - y}  }{ R   } \le (1 - \delta \rho  /  R^2)^{1/2}.
	\end{align*}
\end{proof}
Lastly, we need a simple geometric counting argument which will apply to bad cubes. In the end these bad cubes will satisfy the following ``thinness'' or smallness condition, so we give it the following name.
\begin{defn}\label{defn:thin}
	Let $Q \subset \R^{n}$ be a cube in $\R^n$, $k \ge 3$, and let $\mathcal{F} \subset \mathcal{D}_k(Q)$ be a collection of dyadic subcubes of $Q$ with side length $2^{-k}\ell(Q)$. We say that $\mathcal{F}$ is a $\delta$-thin collection provided that there exists a choice of points $x_q \in q$ for $q \in \mathcal{F}$ so that if $\Delta$ is defined by 
	\begin{align}\label{eqn:defn_thin}
		\Delta \coloneqq \mathrm{Conv} \left( \{ x_q \; : \;  q \in \mathcal{F} \}  \right)
	\end{align}
	then each $q \in \mathcal{F}$ satisfies $B(x_q, \delta \ell(Q)) \not \subset \Delta$.
\end{defn}
Definition \ref{defn:thin} may seem a bit cumbersome, but we choose this formulation simply because it is easy to apply in conjunction with the maximal frequency function $N_a^*(Q)$. Geometrically, a collection $\mathcal{F} \subset \DD_k(Q)$ is $\delta$-thin if its cubes are contained in a thin tubular neighborhood of the boundary of a convex set (namely, $\Delta$ as in \eqref{eqn:defn_thin}) contained in $Q$. We shall soon show that dyadic cubes whose maximal frequency is ``pinched'' near a large constant value for a large range of scales satisfy this condition. This is good, since we have the following estimate on the size of $\delta$-thin collections.

\begin{lemma}\label{lem:thin_sets}
	Let $Q \subset \R^{n}$ be a cube in $\R^n$, and let $\mathcal{F} \subset \mathcal{D}_{k}(Q)$ be a $\delta$-thin collection of subcubes of $Q$ with $2^{-k} \le \delta$. Then $	\# \mathcal{F} \le C_n \delta 2^{kn}$.
\end{lemma}
\begin{proof}
	Let $\Delta$ denote the convex polytope
	\begin{align*}
		\Delta \coloneqq \mathrm{Conv} \left( \{ x_q \; : \; x_q \in \mathcal{F} \} \right)
	\end{align*}
	where the $x_q \in q$ are chosen as in the definition of $\delta$-thin. 
	Since $\Delta \subset Q$ is convex, we have the uniform Minkowski bound
	\begin{align}\label{eqn:minkowski_polytope}
		\HD^{n} \left(  B(\partial \Delta, \epsilon \ell(Q))    \right) \le C_n \epsilon \ell(Q)^{n}, \; \; 0 < \epsilon < 1,
	\end{align}
	with constant $C_n > 1$ depending only on the dimension. Here recall that $B(F, \epsilon)$ denotes the $\epsilon$-tubular neighborhood of the set $F$. 
	Next, we define the ``boundary'' cubes,
	\begin{align*}
		\tilde{\partial} \Delta \coloneqq \{q \in \mathcal{D}_k(Q) \; \; (2^{k+3} \delta q) \cap \partial \Delta \ne \emptyset \}.
	\end{align*}
	We claim that $\mathcal{F} \subset \tilde{\partial} \Delta $. Indeed suppose that there is some $q \in \mathcal{F} \setminus \tilde{\partial} \Delta$. By definition of $\Delta$ we have that $q \cap \Delta \ne \emptyset$, and thus it must be the case that $2^{k+3} \delta q \subset \Delta$. But then $B(x_q, \delta \ell(Q)) \subset 2^{k+3} \delta q \subset \Delta$ contradicts the fact that $\mathcal{F}$ is $\delta$-thin, and thus the claim is proved. 
	
	Altogether, combining $\mathcal{F} \subset \tilde{\partial} \Delta \subset B(\partial \Delta, C_n \delta  \ell(Q)   )$ with \eqref{eqn:minkowski_polytope}, we conclude that $\HD^{n}(\tilde{\partial} \Delta) \le C_n \delta \ell(Q)^{n}  $. Of course, since all cubes in $\tilde{\partial}\Delta$ have the same size, this then yields 
	\begin{align*}
		(\# \tilde{\partial} \Delta) (2^{-k} \ell(Q))^n = \HD^{n}(\tilde{\partial}\Delta )   \le C_n \delta \ell(Q)^n
	\end{align*}
	so that $\# \mathcal{F} \le \# \tilde{\partial} \Delta \le C_n \delta 2^{kn}$ as desired.
\end{proof}

With our geometric lemmas in hand, we move to ``pinching'' properties of the frequency function, which requires some notation. For each $\eta \in (0,1)$, $x \in \partial \Omega$, and $r > 0$, we define
\begin{align*}
	F(x,r) \coloneqq \partial B(x,r) \cap  \{  y \in \Omega \; : \; \abs{\pi_{\R^{n-1}}(y-x)} >   r/2    \},
	\; \; E_{\eta} (x, r) \coloneqq \bigcup_{y \in F(x,r)} B_{\eta r}(y). 
\end{align*}
Our first result says that for solutions $u$ as in \eqref{assmpt} whose frequency is approximately a large constant, $u$ must have some scale where it has mass near the boundary $\partial \Omega$. 
\begin{lemma}\label{lem:mass_close}
	There is an absolute constant $C_1 > 1$ so that the following holds. 
	
	Assume \eqref{assmpt}, $0 \in \partial \Omega$, $B(0, 5C_1) \cap \partial \Omega \subset \Sigma$, and that $\partial \Omega$ is $\tau$-Lipschitz in $B(0,5C_1)$. Suppose also that 
	\begin{align}\label{eqn:largeness_assumpt_1}
		(1 - \delta^3) N_0  \le N_a(0,r) \le (1 + \delta^3) N_0, \text{ for all } 1/2 < r < 5C_1.
	\end{align}
	Then as long as $\delta$ is sufficiently small (depending on the dimension $n$), there is a choice of $a > 1$, $\tau > 0$, and $\overline{N} \gg 1 $ depending on $\delta$ and the dimension $n$ so that $N_0 \ge \overline{N}$ implies 
	\begin{align}
		\int_{E_{\delta^{5/2}}(0,r)} u^2 \; dy > \int_{B(0,r)} u^2 \; dy 
	\end{align}
	for some $r \in (1/2, 5C_1)$. Moreover, the parameter $a > 1 $ can be taken to be of the form $a = 1 + c_n \delta^{5/2}$, where $c_n \in (0,1)$ is a small dimensional constant. 
\end{lemma}
\begin{proof}
	We actually prove a slightly more general statement, but in the end it will be more clear to have fewer variables when applying Lemma \ref{lem:mass_close}. Namely, we show that if $\delta >0$ is sufficiently small, and we choose small parameters $\eta>0$ and $a-1 > 0$ satisfying 
	\begin{align}\label{eqn:param_cond}
		\eta  < \delta^2 / C_n, \qquad \delta^3 < \eta/ C_n, \qquad (a-1) \le \eta/ C_n, 
	\end{align}
	then the assumption \eqref{eqn:largeness_assumpt_1} implies for $N_0$ large and $\tau$ small (depending on all of the above quantities)
	\begin{align*}
		\int_{E_\eta(0,r)} u^2 \; dy \ge \int_{B(0,r)} u^2 \; dy
	\end{align*}
	for some $1/2 < r < 5C_1$. Let's argue by contradiction, so instead assume that  
	\begin{align}\label{eqn:contr_assumpt}
		\int_{E_\eta (0,r)} u^2 \; dy \le \int_{B(0,r)} u^2 \; dy 
	\end{align}
	holds for all such $1/2 < r < 5C_1$. By rotating $\Omega$, we may assume without loss of generality that $\Omega$ is $\tau$-Lipschitz in the $e_n$ direction, so $\partial \Omega$ is the region above a $\tau$-Lipschitz graph.
	
	Notice that if $\tau$ is chosen small enough, then for any $ 3/4 < r < 5C_1$, $E_{\eta/2}(0,r) \subset E_{\eta}(0, r (1 - \eta  /8))$ holds, and so \eqref{eqn:contr_assumpt} actually yields an improvement:
	\begin{align*}
		\int_{E_{\eta/2} (0,r)} u^2 \; dy \le \int_{B(0,r(1-\eta / 8 ))} u^2 \; dy \le C \left( \int_{B(0,r)} u^2 \; dy  \right) e^{ -  2 \log(a) N_a(0, r(1-\eta/8))   },
	\end{align*}
	where the last inequality follows from the definition of $N_a(0, r(1-\eta/8))$ and the fact that $a(1-\eta/8) \le  1$, by the assumption on the choice of $a$. But then the bound  \eqref{eqn:largeness_assumpt_1} then tells us 
	\begin{align}
		\int_{E_{\eta/2}(0,r)} u^2 \; dy \le C \left( \int_{B(0,r)} u^2\; dy   \right) e^{  -\log(a) N_0  },
	\end{align}
	and so for $N_0 \gg 1$ depending on $a$, the right hand side of the above is small, and in particular, $u^2$ has very little mass near the boundary $\partial \Omega$. We will use this fact to get almost-monotonicity for $N(x_\gamma, \cdot)$ at $x_\gamma = - \gamma e_n$ where $ \gamma = \eta/64 > 0 $ is very small.
	
	Fix any $3/4 < r < 4C_1$. Using that $\gamma  < \eta r/ 16$, we have for $\tau$ sufficiently small the inclusion of sets
	\begin{align*}
		B \left(  \partial B(x_\gamma, r + \gamma )  \cap \partial \Omega ,\eta r/4 \right) \subset E_{\eta/2}(0,r),
	\end{align*}
	and thus we obtain 
	\begin{align*}
		\int_{ B(  \partial B(x_\gamma, r+\gamma) \cap \partial \Omega , \eta r/4 ) } u^2 \le \int_{E_{\eta/2}(0,r)} u^2 \le e^{-\log(a) N_0 } \int_{B(0,r)} u^2 \le e^{-\log(a) N_0} \int_{B(x_\gamma, r+ \gamma)} u^2. 
	\end{align*}
	The inequality $a-1 < \eta/64$ and the fact that $\gamma < \eta/32$ gives that $a((1-\eta/2)(r+\gamma) +\gamma) < r $, and so the inclusions 
	\begin{align*}
		B(x_\gamma, (r+\gamma)(1-\eta/2)) \subset B(0, (r+\gamma)(1-\eta/2) + \gamma), \qquad B(0, r) \subset B(x_\gamma, r +  \gamma),
	\end{align*}
	and the lower bound on $N_a(0,r)$ yields
	\begin{align*}
		\int_{ B(x_\gamma, (r+\gamma)(1-\eta/2) ) } u^2 \le C e^{- c\log(a) N_0} \int_{B(x_\gamma, r+\gamma )} u^2
	\end{align*}
	for all such radii $3/4  <r < 4C_1$. Combining the previous two integral estimates, we conclude by Lemma \ref{lem:almost_monoton_bdry} that
	\begin{align}\label{eqn:almost_monotone_nomass}
		\dfrac{d}{dr} N_u(x_\gamma, r) \ge -1
	\end{align}
	for all $1 < r < 4C_1$, as long as $N_0$ is large and $\tau$ is small, depending on $a$, $\eta$, and the dimension $n$. 
	
	Next, we claim that $N_{b}(x_\gamma, 1+(3/4)\gamma)$ is large, where $b \coloneqq (2+\gamma)/(1+(3/4)\gamma) \approx 2$. Indeed, basic geometry shows that $B(x_\gamma, 1 +(3/4)\gamma) \cap \Omega \subset  B_1 \cup E_{\eta/2}(0,1)$ since $\gamma < \eta/16$. The main point is that $\partial B(x_\gamma, 1 +(3/4)\gamma) \cap \partial B(0,1)$ meet (in the upper half space) in a small circle near $x_n = 3/4$ for $\gamma$ sufficiently small, and thus $x \in (B(x_\gamma, 1+(3/4)\gamma)\setminus B(0,1)) \cap \Omega$ implies that $\abs{\pi_{\R^{n-1}}(x)} > \sqrt{1 - (3/4)^2 - 3/16} = 1/2$ for $\gamma$ small enough. Indeed, $\partial B(x_\gamma, 1 + (3/4)\gamma) \cap \partial B(0,1) \cap \R^n_+$ is given by the set of points $(x', x_n)$ with $\abs{(x',x_n)} =1 $ satisfying $x_n > 0$ and 
	\begin{align*}
		\abs{x'}^2 + (x_n+\gamma)^2 = (1 + (3/4)\gamma)^2,
	\end{align*}
	or in other words, $x_n = 3/4 - (7/32)\gamma \approx 3/4$. Thus we may use $\int_{E_{\eta/2}(0,1)}u^2 \le \int_{B(0,1)} u^2$ to obtain 
	\begin{align*}
		\int_{B(x_\gamma, 1+(3/4)\gamma)} u^2 \le 2 \int_{B_1} u^2.
	\end{align*}
	On the other hand, we have the inclusion $B_{2+\gamma}(x_\gamma) \supset B_2$, and $N_a(0, r) \ge N_0(1-\delta^3)$ for $r \in [1,2]$ and Lemma \ref{lem:change_a} yield
	\begin{align*}
		\int_{B(x_\gamma, 2+\gamma)} u^2 \ge \int_{B(0,2)} u^2 = 2^{n}2^{2N_2(0,1)} \int_{B(0,1)} u^2 \ge 2^{n + 2N_0(1-\delta^3)(1 - C (a-1))} \int_{B(0,1)} u^2.
	\end{align*}
	Combining our estimates from above and below, we have that 
	\begin{align*}
		2N_b(x_\gamma, 1+(3/4)\gamma) & = \frac{1}{\log(b)} \log \left( \frac{ \fint_{B(x_\gamma, 2+\gamma) } u^2  }{ \fint_{B(x_\gamma, 1+(3/4)\gamma)} u^2  }  \right) \\
		& \ge 2N_0(1-\delta^3)(1 - C (a-1)) \frac{\log(2)}{\log(b)} - C_n \\
		& \ge 2N_0(1-\delta^3)(1 - C(a-1))(1 + c \gamma) - C_n,
	\end{align*}
	where the last inequality follows from $b = 2-\tfrac{\gamma}{2 + (3/2)\gamma } < 2$ and expanding the logarithm. By taking $C_n$ large in \eqref{eqn:param_cond}, we have $(a-1) \ll \gamma$, $\delta^3 \ll \gamma$, and so if $N_0$ is large,  we readily obtain $N_b(x_\gamma, 1 + (3/4)\gamma) \ge N_0(1 + \tfrac{c}{2} \gamma)$. Using the almost-monotonicity of \eqref{eqn:almost_monotone_nomass}, we further conclude for $1 < \tilde{a} \le 3$,
	\begin{align*}
		N_{\tilde{a}}(x_\gamma, C_1) & = \frac{1}{\log(\tilde{a})} \int_{C_1}^{\tilde{a}C_1} \frac{N(x_\gamma, t)}{t} \; dt \\
		& \ge N(x_\gamma, 2 + \gamma) - 3C_1 \\
		& \ge N_b(x_\gamma, 1+(3/4)\gamma) - 4C_1 \ge N_0(1+ \tfrac{c}{2} \gamma) - 4 C_1.
	\end{align*}
	But then Lemma \ref{lem:change_cent_N_a} applied with parameters defined by $r + \abs{x_\gamma} = r + \gamma = C_1$, $\tilde{a} = (2 - \gamma/r)/(1+\gamma/r)$ gives us that 
	\begin{align*}
		N_2(0,r) & \ge \left( 1 - (C/C_1)\gamma \right) N_{\tilde{a}}(x_\gamma, C_1) - C_n/\log(2) \\
		& \ge \left( 1 - (C/C_1)\gamma \right) \left( 1 + \tfrac{c}{2} \gamma \right) N_0 - C_n - 4 C_1. 
	\end{align*}
	By choosing $C_1 \gg 1$ large enough (and then $N_0$ large enough depending on $n$ and $C_1$) we conclude that for some absolute constant $\tilde{c} > 0$, 
	\begin{align*}
		N_2(0,r) \ge (1 + \tilde{c}\gamma) N_0.
	\end{align*}
	Once again applying Lemma \ref{lem:change_a}, we see that 
	\begin{align*}
		N_a(0,s) \ge (1 + \tilde{c}\gamma) (1-C(a-1))  N_0 \ge (1 + \tfrac{\tilde{c}}{2} \gamma    ) N_0,
	\end{align*}
	for some $r \le s \le 2r \le 3C_1$, since $(a-1) \ll \gamma$. The above contradicts the assumption \eqref{eqn:largeness_assumpt_1} since $\delta^3 \ll \gamma$, thereby completing the proof by contradiction.
	
	One now notes that the conclusion of the Lemma follows by taking $\eta = \delta^{5/2}$, $a$ as above, and $\delta$ small enough. 	
\end{proof}

Using Lemma \ref{lem:mass_close} as a tool, we prove the boundary simplex lemma. This estimate that follows is the main geometric ingredient of the main result of this section, which is Main Lemma \ref{cor:main_tool}.
\begin{lemma}[Boundary simplex lemma]\label{lem:triangle_pinching}
	
	Assume \eqref{assmpt}, $0 \in \partial \Omega$, $B(0, \delta^{-3}) \cap \partial \Omega \subset  \Sigma$, and that $\partial \Omega$ is $\tau$-Lipschitz in $B(0, \delta^{-3})$ in the $e_n$ direction. 
		
	Let $x_i \in \partial \Omega \cap B(0,1)$ for $ 1 \le i \le m$ be points so that $m \ge n$ and 
	\begin{enumerate}[(i)]
		\item $(1-\delta^3) N_0 \le N_a(x_i, r) \le (1 + \delta^3) N_0$ for all $1 /2 < r < \delta^{-3}/2$,
		\item if $\Delta \subset \R^{n-1} \times \{0\}$ is the convex polytope generated by $\pi_{\R^{n-1}}(x_i)$, then $B(0, \delta) \cap \left( \R^{n-1} \times \{0\}\right) \subset \Delta$.
	\end{enumerate}	
	Then as long as $\delta$ is sufficiently small, $a = 1 + c_n \delta^{5/2}$ is chosen as in Lemma \ref{lem:mass_close}, $N_0$ is large and $\tau$ is small depending on $\delta$, then one of the inequalities
	\begin{align*}
		N_a(0, r) \ge (1 + \delta^{3}) N_0 \text { or } N_a(0,r) \le (1-\delta^3) N_0,
	\end{align*}
	must hold for some $1/2 < r < \delta^{-3}/2$. 
	
\end{lemma}
\begin{proof}
	We again argue by contradiction, and assume instead that 
	\begin{align*}
		(1-\delta^3) N_0 \le N_a(0, r) \le (1+ \delta^{3}) N_0 \text{ for } 1/2 < r < \delta^{-3}/2,
	\end{align*}
	where $\delta$ is small enough so that $\delta^{-3} \gg C_n \delta^{-2}$. Consider the large radius $R_0 \coloneqq 10 n/\delta$, and apply Lemma \ref{lem:mass_close} in the range $[R_0, 5C_1 R_0]$ to obtain some $R_0 \le r \le 5C_1 R_0$ so that 
	\begin{align*}
		\int_{ E_{\delta^{5/2}}  ( 0,r)   } u^2 \ge \int_{B(0,r)} u^2. 
	\end{align*}
	By a simple covering argument then, there must be some $y \in \partial B(0,r) \cap F(0,r)$ so that 
	\begin{align*}
		\int_{B(y,\delta^{5/2} r)} u^2 \ge c_\delta \int_{B(0,r)} u^2,
	\end{align*} 
	for some small $c_\delta >0$ depending on $n$ and $\delta$. 
	Also, the definition of $F(0,r)$ is so that $\abs{\pi_{\R^{n-1}}(y)} > r/2 \ge 5n/\delta$, and so Corollary \ref{cor:triangle_vertices} (applied to the projections $\pi_{\R^{n-1}}(x_i)$) and the fact that $\partial \Omega$ is $\tau$-Lipschitz implies that for some index $1 \le i \le n$, 
	\begin{align*}
		\frac{\abs{x_i-y}}{r} & \le \frac{\tau + \abs{ \pi_{\R^{n-1}}(x_i) -   y   }  }{r} \\
		& \le \tau + \left(1 - \delta \abs{ \pi_{\R^{n-1}}(y)}/r^2   \right)^{1/2} \\
		& \le \tau + (1 - 5 n \delta^2 )^{1/2} \le 1 - 2c_n \delta^2 
	\end{align*}
	for $\tau$ chosen small enough depending on $\delta$, where $c_n \in (0,1)$ is a small dimensional constant. Notice that for $\delta$ small enough, we have the inclusion
	\begin{align*}
		B(x_i, r(1-c_n\delta^2)) \supset B(y, \delta^{5/2}r),
	\end{align*}
	and so in particular we conclude
	\begin{align}\label{eqn:low_1}
		\int_{B(x_i, r(1-c_n\delta^2))} u^2 \ge c_\delta \int_{B(0,r)}u^2.
	\end{align}
	
	Since we assume that $N_a(x_i, s) \ge N_0(1-\delta^3)$, we notice that for $k \ge 1$ satisfying $2^k r \le \delta^{-3}/4$, we have 
	\begin{align*}
		\fint_{B(x_i, 2^k r(1-c_n \delta^2))} u^2 & = 2^{2kN_{2^k}(x_i, r(1-c_n \delta^2)  )} \fint_{B(x_i, r(1-c_n \delta^2))} u^2 \\
		& \ge 2^{ 2kN_0(1-\delta^3)(1 - C(a-1)) - C_\delta } \fint_{B(0,r)} u^2 
	\end{align*}
	by Lemma \ref{lem:change_a} and \eqref{eqn:low_1}. On the other hand, we also have by the same lemma setting $b_k = 2^k(1-c_n\delta^2) + 1/r$,
	\begin{align*}
		\fint_{B(x_i, 2^k r(1-c_n \delta^2))} u^2 & \le C \fint_{ B(0, 2^k r(1-c_n \delta^2) + 1 ) } u^2 \\
		& =C \left( 2^k(1-c_n \delta^2) + 1/r  \right)^{2N_{b_k}(0,r)} \fint_{B(0,r)} u^2 \\
		& \le C \left( 2^k(1-c_n \delta^2) + 1/r  \right)^{2N_0(1+ \delta^3)(1 + C(a-1))} \fint_{B(0,r)} u^2 \\
		& = C 2^{ 2k N_0(1+\delta^3)(1+C(a-1))   } \left(  1 - c_n \delta^2 + 1/(r2^k) \right)^{2N_0(1+ \delta^3)(1 + C(a-1))} \fint_{B(0,r)} u^2.
	\end{align*}
	Now if one chooses $k \ge 1$ large enough so that $1/(r2^k) < c_n\delta^2/2$, namely, $k \ge \log_2(1/\delta) + \log(C_n)$ for some large $C_n > 1$, we conclude 
	\begin{align*}
		\fint_{B(x_i, 2^k r(1-c_n \delta^2))} u^2 & \le C 2^{ 2k N_0(1+\delta^3)(1+C(a-1))   } \left(  1 - \tfrac{c_n}{2} \delta^2 \right)^{2N_0 } \fint_{B(0,r)} u^2,
	\end{align*}
	which, combined with our upper bound give us the inequality
	\begin{align*}
		k N_0 (1-\delta^3)(1 - C(a-1)) - C_\delta \le k N_0(1+\delta^3)(1+C(a-1)) + N_0 \log_2(1 - \frac{c_n}{2} \delta^2 ).
	\end{align*}
	Taking $k  =  \log_2(1/\delta) + \log(C_n)$ for a large $C_n > 1$ then gives the contradiction for $\delta$ small and $N_0$ large enough. Notice that we are also using the fact that $2^k r \le C_n/\delta^2 \ll \delta^{-3}$, and so our assumptions on $N_a(x_i, \cdot )$ are valid for such large radii.
\end{proof}

With the previous lemma in hand, we prove our main result on the ``dropping'' properties of the maximal frequency function.

\begin{proof}[\bf Proof of the Main Lemma \ref{cor:main_tool}]
	Since we have the flexibility to choose $\delta$ sufficiently small enough, we will prove the lemma with $\delta^3$ in place of $\delta$, so that our goal is to show
	$$\#\cB_{\delta^3}(Q) \leq 2^{k(n-2+\eta)}$$
	for $\delta >0$ small and to be determined.

	Let $Q \in \DD_\Sigma$ as in the statement of the Lemma, and denote $N^* \coloneqq N^*_{a}(Q)$ for convenience. We take $k_0 \ge 3$ large, define $\delta \coloneqq 2^{-k_0}$, and consider $k$ of the form $k = (3+m)k_0$ for $m \gg 1$. Furthermore, let us define $a \coloneqq 1 + c_n \delta^{5/2}$ as in Lemma \ref{lem:triangle_pinching}, and
	assume $N^*$ is large enough so that Lemma \ref{lem:triangle_pinching} holds for maximal frequency larger than $N_0 \ge N^*/2$. Consider any $3 k_0 \le j < (2+m) k_0$ and any $P \in \DD_{\Sigma, j}(Q)$. We call any subcube $p \in \DD_{\Sigma, k_0}(P)$ \emph{bad} provided that $N_{a}^*(p) \ge (1-2 \delta^3) N^*$, and let $\mathcal{F}(P) \subset \DD_{\Sigma, k_0}(P)$ denote the bad subcubes of $P$. We claim that $\pi_{\R^{n-1}}(\mathcal{F}(P)) = \{\pi_{\R^{n-1}}(p) \; : \; p \in \mathcal{F}(P) \}$ is a $(C_n \delta)$-thin collection of $\DD_{\R^{n-1}, k_0}(\pi_{\R^{n-1}}(P))$, when viewed as a collection of cubes in $\R^{n-1}$. 
	
	Indeed for each $p \in \mathcal{F}(P)$, by definition of $N_{a}^*(p)$ we may find a point $x_p \in p \cap \partial \Omega$ and $16 \ell(p) \le r_p \le 32 \ell(p)$ so that $N_{a}(x_p, r_p) \ge (1 - 2 \delta^3)N^* $. Notice also by definition of $N_{a}^*(Q)$, we also have that $N_{a}(x_p, 24  \ell(Q)) \le N^*$, since $x_p \in Q \cap \partial \Omega $. By the almost-monotonicity result, Corollary \ref{cor:almost_monotone}, we have for $\tau$ chosen small depending on $\delta$, $k_0$, and $m$, that  
	\begin{align}\label{eqn:pinched}
		(1 - 3 \delta^3) N^* \le N_{a}(x_p , s ) \le (1 + \delta^3) N^*, \; \; 48 \ell(p) \le s \le 16 \ell(Q).
	\end{align}
	Since the ratio of the scales in \eqref{eqn:pinched} satisfies $16\ell(Q)/ (48 \ell(p)) \ge \delta^{-3}$, one readily applies (a rescaled) Lemma \ref{lem:triangle_pinching} to the points $x_p$ to conclude that $\pi_{\R^{n-1}}(\mathcal{F}(P)) \subset \mathcal{D}_{\R^{n-1},k_0}(\pi_{\R^{n-1}}(q))$ is $(C_n \delta)$-thin. Then, Lemma \ref{lem:thin_sets} 
	gives that 
	\begin{align}\label{eqn:one_step_bad}
		\# \mathcal{F}(P) = \# \pi_{\R^{n-1}}(\mathcal{ F }(P)) \le C_n \delta 2^{k_0(n-1)} = C_n 2^{k_0(n-2)}.
	\end{align}
	Notice that we have the right dimensionality $(n-2)$ in the above.
	
	To conclude, recall $q \in \cB_{\delta^3}(Q)$ means that $N_{a}^*(q) \ge (1-\delta^3) N_0$. Now if we write the chain of cubes 
	\begin{align*}
		q = q_{m+3} \subset q_{m+2} \subset \cdots \subset q_1 \subset q_0 = Q, \; \; q_{\ell} \in \mathcal{D}_{\Sigma, k_0}(q_{\ell-1}) \text{ for } 1 \le \ell \le m+3,
	\end{align*}
	then the almost monotonicity Lemma \ref{lem:almost_monotonicity} for $\tau$ small enough gives that $N_{a}^*(q_\ell) \ge (1 - 2\delta)^3 N^*$ for all $1 \le \ell \le m+3$. That is, each such $q_\ell \in \mathcal{D}_{\Sigma, k_0}(q_{\ell-1})$ is a bad subcube of $\mathcal{D}_{\Sigma, k_0}(q_{\ell-1})$. For $\ell \ge 4$, $\# \mathcal{F}(q_{\ell-1}) \le C_n \delta^{k_0(n-2)}$ by \eqref{eqn:one_step_bad}, and so we conclude
	\begin{align*}
		\# \cB_{\delta^3}(Q) \le 2^{3 k_0(n-1)} \left(  C_n 2^{k_0 (n-2)} \right)^m  = 2^{  (m+3) k_0   \left( (n-2) + \tfrac{3}{m+3} +  \tfrac{ m \log_2(C_n) }{ (m+3) k_0  }   \right)    }.
	\end{align*}
	Choosing $k_0, m \ge 1$ large depending on $\eta$, we can guarantee that $3/(m+3) + \log_2(C_n)/k_0 \le \eta$, and so we conclude recalling that $k = (m+3) k_0$, 
	\begin{align*}
		\# \cB_{\delta^3}(Q) \le 2^{k(n-2+\eta)},
	\end{align*}
	as desired.	
\end{proof}

% ********************************************************************************************
\vv

\section{The Minkowski dimension of the set of points of infinite order of vanishing}\label{sec:minkowski}

\vv

With Main Lemma \ref{cor:main_tool} in hand, we move to proving Theorem \ref{teoMinkowski}. Consider now a fixed cube $R_0\in\DD_\Sigma$ with $\ell(R_0)$ small enough. 
Denote 
\begin{equation}\label{eqERN00}
E_{R_0,N_0} = \{x\in R_0: N_a^*(Q)>4N_0 \text{ for all $Q$ such that $x\in Q\in\DD_\Sigma(R_0)$}\}.
\end{equation}
We intend to show that $\dim_M(E_{R_0,N_0})\leq n-2$, where $\dim_M$ denotes the Minkowski dimension. To this end, for any  $k$ fixed as in Main Lemma \ref{cor:main_tool} and any $m\geq 0$, denote
$$\cA_m(R_0) = \DD_{\Sigma,mk}(R_0).$$
Consider a cube $Q\in \cA_m(R_0)$ and for $j=0,\ldots,m$, let $Q_j\in \cA_j(R_0)$ be the cube that contains $Q$ (so that it is the $(m-j)$-ancestor of $Q$ in $\bigcup_i\cA_i(R_0)$). 
For some $\lambda\in (0,1)$ to be chosen below, we say that a cube $Q\in \cA_m(R_0)$ is nice, and we write $Q\in\Nice(\lambda,\delta,k,m)$, if at least
$m\lambda$ of the cubes $Q_j$, with $j=1,\ldots,m$, satisfy $Q_j\in \cG_\delta(Q_{j-1})$. Otherwise, we say that $Q$ is ugly and we write
$Q\in\Ug(\lambda,\delta,k,m)$. Our first Lemma is a Minkowski estimate on ugly cubes.

\begin{lemma}\label{lem4.2}
Let $R_0$ be as above and let $\alpha>2(\eta+\lambda)$. Then, one can chose $k$ large enough (depending on $\alpha$ and $\lambda$) so that
$$\sum_{Q\in\Ug(\lambda,\delta,k,m)}\ell(Q)^{n-2+\alpha}\leq C_1\,e^{-m}\ell(R_0)^{n-2+\alpha}.$$
\end{lemma}

\begin{proof}
By Main Lemma \ref{cor:main_tool},
for any given $j\geq 1$ and $R\in \cA_{j-1}(R_0)$, assuming $\lambda m\in\N$, the proportion $p_G$ of cubes $Q\in\cA_j(R_0)$ contained in $R$ such that $Q\in \cG_\delta(R)$  is at least
$$p_G\geq  1- \frac{2^{k(n-2+\eta)}}{2^{k(n-1)}} = 1- 2^{-k(1-\eta)}.$$
Then, by the formula for the cumulative binomial distribution, the probability\footnote{We consider a probability measure on the family
$\cA_m(R_0)$ which assigns equal probability to all the cubes of the family.}
 $p_{\Ug}$ that a cube $Q\in\cA_m(R_0)$ belongs to $\Ug=\Ug(\lambda,\delta,k,m)$ satisfies
$$p_{\Ug} \leq \sum_{j=0}^{\lambda m} \binom{m}{j} \,p_G^j\,(1-p_G)^{m-j} = (m-\lambda m)\,\binom{m}{\lambda m}
\int_0^{1-p_G} t^{m-\lambda m -1}\,(1-t)^{\lambda m}\,dt.$$
For the last identity, see \cite[eq. (6.6.4), p. 263]{AbramowitzStegun}, for example.
 Using the standard estimate
 $$\binom{m}{j}\leq \frac{m^j}{j!} \leq \left(\frac{e\,m}j\right)^j,$$
 and denoting $p_B=1-p_G$, we deduce
$$p_{\Ug} \leq m(1-\lambda)\left(\frac{e}\lambda\right)^{\lambda m}
\int_0^{p_B} t^{m-\lambda m -1}\,dt = \left(\frac{e}\lambda\right)^{\lambda m} p_B^{m(1-\lambda)}.$$
Therefore, since $\#\DD_{\Sigma,mk}(R_0) = 2^{mk(n-1)}$,
\begin{align*}
\#\Ug&\leq \left(\frac{e}\lambda\right)^{\lambda m} p_B^{m(1-\lambda)} 2^{mk(n-1)}\\
&= \left(\frac{e}\lambda\right)^{\lambda m} 2^{-mk(1-\eta)(1-\lambda)}
2^{mk(n-1)} = \left(\frac{e}\lambda\right)^{\lambda m} 2^{mk(n-2+\eta+\lambda-\eta\lambda)}.
\end{align*}
Consequently, since the cubes $Q\in \Ug(\lambda,\delta,k,m)$ satisfy $\ell(Q)=2^{-mk}\ell(R_0)$, we have
%denoting $\ell_m= 2^{-km}\ell(R_0)$,
\begin{align*}
\sum_{Q\in\Ug(\lambda,\delta,k,m)}\ell(Q)^{n-2+\alpha} &\leq \left(\frac{e}\lambda\right)^{\lambda m} 2^{mk(n-2+\eta+\lambda-\eta\lambda)}\,2^{-mk(n-2+\alpha)}\ell(R_0)^{n-2+\alpha} \\
& \leq \left(\frac{e}\lambda\right)^{\lambda m}2^{mk(-\alpha+\eta+\lambda)}\ell(R_0)^{n-2+\alpha}\\
& = \exp\big[m[\lambda   (1-\log\lambda) + k\log2\,(-\alpha+\eta+\lambda)]\big]\,\ell(R_0)^{n-2+\alpha}. 
\end{align*}
Since we assume $\alpha>2(\eta+\lambda)$, we deduce
$$\lambda   (1-\log\lambda) + k\log2\,(-\alpha+\eta+\lambda)
\leq \lambda   (1-\log\lambda)  -\alpha k\frac{\log2}2
$$
For $k$ large enough depending on $\lambda$ and $\alpha$, the right hand side is smaller than $-1$, and the lemma follows.
\end{proof}
\vv

\begin{lemma}\label{lem4.3}
Let $R_0$ $\delta$, and $\lambda$ be as above. If $Q\in \Nice(\lambda,\delta,k,m)$, then
$$N^*_a(Q) \leq \max\big(4N_0,\,(1-\delta/2)^{\lambda m}  N^*_a(R_0)\big).$$
\end{lemma}

\begin{proof}
Let $Q\in \Nice(\lambda,\delta,k,m)$. By Lemma \ref{lemCJPP2}, if there exists some cube $R\in\cA_j(R_0)$ containing $Q$ with $0\leq j\leq m$ such that
$N_a^*(R)\leq N_0$, it follows that $N_a^*(Q)\leq 4N_0$. 
Suppose now that any cube $R\in\cA_j(R_0)$ containing $Q$ with $0\leq j\leq m$ satisfies
$N_a^*(R)\leq N_0$. Denote by $R_0,R_1,\ldots,R_m=Q$ this family of cubes, so that $R_j\subset R_{j-1}$.
Then, since at least $\lambda m$ of these cubes $R_j$ are such that $R_j\in\cG_\delta(R_{j-1})$, by the definition of $\cG_\delta(R_{j-1})$ 
and Lemma \ref{lem:almost_monotonicity} we deduce that
$$N_a^*(Q) \leq (1-\delta)^{\lambda m} (1+\ve)^{1-\lambda m}N_a^*(R_0) \leq (1-\delta)^{\lambda m} (1+\ve)^{m}N_a^*(R_0).$$
If $\ve$ is chosen small enough, depending on $\delta$ and $\lambda$ (but independent of $m$), we get
$$(1-\delta)^{\lambda m} (1+\ve)^{m} = [(1-\delta)^{\lambda} (1+\ve)]^{m} \leq (1-\delta/2)^{\lambda m},$$
which proves the lemma.
\end{proof}
\vv

\begin{lemma}\label{lem4.4}
Let $R_0$ be as above. Then, for any $m$ large enough,
$$E_{R_0,N_0}\subset \bigcup_{Q\in\Ug(\lambda,\delta,k,m)} Q.$$
Consequently,
$$\cM^{n-2+\alpha}(E_{R_0,N_0})=0.$$
\end{lemma}

\begin{proof}
The inclusion claimed above follows from Lemma \ref{lem4.3}, taking $m$ large enough so that 
$$(1-\delta/2)^{\lambda m}  N_a^*(R_0)\leq 4N_0.$$
By Lemma \ref{lem4.2}, then we deduce that
$$\cM^{n-2+\alpha}(E_{R_0,N_0})\leq C\limsup_{m\to\infty} \bigg(\sum_{Q\in\Ug(\lambda,\delta,k,m)}\ell(Q)^{n-2+\alpha}\bigg)\lesssim \limsup_{m\to\infty}e^{-m}=0.$$
\end{proof}
\vv

\begin{rem}
The constants $\ve,\delta,k,\eta,\lambda,\alpha,a,\tau_0$ are chosen as follows. First we choose $\alpha\in (0,1)$. Next we choose
$\eta$ and $\lambda$ so that $2(\eta+\lambda)<\alpha$ (for example, we could take $\eta=\lambda = \alpha/8$), which ensures that Lemma 
\ref{lem4.2} can be applied. Then we select $k$ depending on $a$ and $\lambda$ so that Lemma \ref{lem4.2} holds.
Afterwards, we choose $\delta$ and $a$ depending on $\eta$ to guarantee that we can apply Main Lemma \ref{cor:main_tool}. The constants $\ve,\delta$
appear in Lemma \ref{lem4.3}, for arbitrary $\eta>0$. So ultimately, they depend on $\eta$. The constant $\tau_0$ is chosen at the very end to ensure that the slope of $\Sigma$ is small enough inside the required cubes, depending on all other parameters.
\end{rem}
\vv

\begin{proof}[\bf Proof of Theorem \ref{teoMinkowski}]
We cover the set $K$ with a finite collection of cubes $R_i\in\DD_\Sigma$ small enough. Denote 
$\wt K = \bigcup R_i$ and set
$$E_{N_0} = \{x\in K: N_a^*(Q)>4N_0 \text{ for all $Q\in \DD_\Sigma$  such that $x\in Q\subset R_i$ for some $i$}\}.$$
By Theorem \ref{teo1} and Lemma \ref{lemCJPP2}, it is immediate to check that the set of points from $K$ where $u$ vanishes to infinite order is contained in $E_{N_0}$, assuming the cubes $R_i$ small enough if necessary.
Then, by Lemma \ref{lem4.4}, 
 $$\cM^{n-2+\alpha}(E_{N_0})\leq \sum_i \cM^{n-2+\alpha}(E_{R_i,N_0}) =0.$$
\end{proof}

\vv

% ********************************************************************************************

\section{The Hausforff dimension of the singular set at the boundary}\label{sec:hausdorff}

We now move to the proof of Theorem \ref{teoHausdorff}. First, we compare the Kukavica--Nystr\"om frequency function $N_v(x,r)$ with the Almgren frequency function $\wt N_v(x,r)$, for a function $v$ harmonic in $B(x,r)$ continuous up to the boundary.

\begin{lemma}\label{lemfrequencies}
Let $v$ be a function continuous in $\bar B(x,r)$ and harmonic in $B(x,r)$.
Then $N_v(x,r)\leq \wt N_v(x,r)$.
\end{lemma}

\begin{proof}
By continuity, it suffices to prove that $N_v(x,s)\leq \wt N_v(x,s)$ for all $0<s<r$.
To this end, take $a>1$ such that $as\leq r$.
Then, denoting $h(x,t)=h_v(x,t)$, we have
$$\log_a \frac{h(x,as)}{h(x,s)} \geq 2N(x,s),$$
or equivalently,
\begin{equation}\label{eqeqhn51}
h(x,as) \geq a^{2N_v(x,s)}\,h(x,s).
\end{equation}
Denote
$$\wt h(x,t) = \fint_{\partial B(x,t)}v^2\,d\HH^{n-1}.$$
By polar coordinates and a change of coordinates, we have
\begin{align*}
h(x,s) & = \frac1{m(B(x,s))} \int_0^s \wt h(x,t) \,\HH^{n-1}(\partial B(x,t))\,dt \\
%& = \frac1{m(B(x,s))} \int_0^1 \wt h(x,s t) \,\HH^{n-1}(\partial B(x,st))\,s\,dt\\
& =\frac1{m(B(x,1))} \int_0^1 \wt h(x,s t) \,\HH^{n-1}(\partial B(x,t))\,dt.
\end{align*}
Analogously,
$$h(x,as)  =\frac1{m(B(x,1))} \int_0^1 \wt h(x,as t) \,\HH^{n-1}(\partial B(x,t))\,dt.$$
Then, from the last two identities and \rf{eqeqhn51} we infer that there exists some $t\in (0,1)$ such that 
$$\wt h(x,as t)\geq a^{2N_v(x,s)}\,\wt h(x,s t).$$
Equivalently,
$$\log_a \frac{\wt h(x,as t)}{\wt h(x,s t)}\geq 2N_v(x,s).$$
Using now that
$$\log_a \frac{\wt h(x,as t)}{\wt h(x,s t)}\leq 2\wt N_v(x,ast) \leq 2\wt N_v(x,as),$$
we infer that
$$N_v(x,s)\leq \wt N_v(x,as).$$
Since this holds for any $a>1$ arbitrarily close to $1$, we get $N_v(x,s)\leq \wt N_v(x,s)$.
\end{proof}

\vv

\begin{lemma}\label{lemNdecreix}
Let $Q\in\DD_\Sigma$ such that $N^*(Q)\leq 2N_0$ and let $\ve>0$. If $\ell(Q)$ is small enough (depending only on $N_0$ and $\ve$) and $0<s<r\leq \ell(Q)$, then for any $x\in Q$,
$$N(x,s)\leq N(x,r)+\ve.$$
\end{lemma}

The arguments are similar to the ones in the first part of the proof of Theorem \ref{teo2}. However, for completeness, we show the detailed proof.

\begin{proof}
As in \rf{eqdif8bn}, for any $a>1$, it holds that
$$\bigg|N(x,r) - \frac1{2}\,\log_a\frac{h_{u}(x,ar)}{h_{u}(x,r)}\bigg| \leq 
\frac1{\log a} \int_r^{ar} |N(x,r) -N(x,t)|\,\frac{dt}t$$
By Lemma \ref{lemCJPP2}, 
$$D_x:=\sup_{0<t\leq2\ell(Q)}\frac{h(x,2t)}{h(x,t)} \lesssim 2^{CN_0}.$$
Then, by Lemma \ref{lemfac1}, for $t\in [r,ar]$ we have
$$|N(x,r) -N(x,t)| \leq \sup_{\ell\in[r,ar]} |\partial_\ell N(x,\ell)|\,|a-1| r\lesssim D_x \,|a-1|\leq C(N_0)\,|a-1|.$$
Therefore, 
$$\bigg|N(x,r) - N_a(x,r)\bigg| \lesssim C(N_0) \,|a-1|.$$
Analogously, for $0<s<r$,
$$\bigg|N(x,s) - N_a(x,s)\bigg| \lesssim C(N_0) \,|a-1|.$$
The last two estimates together with Lemma \ref{lemimportant} give, for $r$ small enough,
\begin{align*}
N(x,s) & \leq N_a(x,s) + C(N_0) \,|a-1| \\
&\leq N_a(x,r) + \ve+ C(N_0) \,|a-1| \\ &\leq N(x,r) + \ve+ C(N_0) \,|a-1|,
\end{align*}
with $\ve>0$  as in \rf{eqdobs82}. Choosing $a$ close enough to $1$ and $\ve$ small enough, which in turn require $\ell(Q)$
small enough, the lemma follows.
\end{proof}

\vv
We need the following key result, which follows from the results of Naber and Valtorta \cite{Naber-Valtorta} and compactness arguments.

\begin{lemma}\label{lemNV}
Let $N_2,m_0\geq1$, let $K\subset\Sigma$ be compact, and let $Q\in\DD_\Sigma$ be such that $Q\subset K$ and $N^*(Q)\leq N_2$.  Denote by 
$\cS_{m_0}(Q)$ the family of cubes $P\in\DD_{\Sigma,m_0}(Q)$ for which there exists some $x\in \overline{P}$ such that $N(x,\ell(P))>3/2$.
Then, if $Q$ is sufficiently small (depending on $m_0$, $C_2$, and $K$),
$$\sum_{P\in \cS_{m_0}(Q)}\ell(P)^{n-2} \leq C_2\,\ell(Q)^{n-2},$$
where $C_2$ only depends on $n$ and $N_2$. 
\end{lemma}

\begin{proof}
Suppose that the thesis of the lemma fails. Then there exists a sequence of cubes $Q_k\in \DD_\Sigma$ with $Q_k\subset K$, $\ell(Q_k)\to0$ such that $N^*(Q_k)\leq N_2$
and 
$$\sum_{P\in \cS_{m_0}(Q_k)}\ell(P)^{n-2} > C_2\,\ell(Q_k)^{n-2},$$
for some large constant $C_2$ to be determined below.
We consider the sequence of renormalized functions defined by
$$u_k(y) = \frac1{h(x_{Q_k},16\ell(Q_k))^{1/2}}\,u\big(\ell(Q_k) y+x_{Q_k}\big),$$
so that
$$
h_{u_k}(0,16)=1,\qquad
h_{u_k}(0,32)\leq 2^{2N_2},\qquad
h_{u_k}(0,64)\leq 2^{4N_2}.
$$
By Lemma \ref{lemCJPP2} and Lemma \ref{lemblowup}, up to a subsequence, the functions $u_k$ converge
locally uniformly in $\R^n$ and strongly in $W^{1,2}_{\mathrm{loc}}(\R^n)$ to some function $v\in C(\R^n)\cap W^{1,2}_{\mathrm{loc}}(\R^n)$
that is harmonic in some open half space $H$ with $0\in\partial H$, so that moreover $v$ is not identically $0$ in $H$.

From the locally uniform and strong convergence in $W^{1,2}_{\mathrm{loc}}(\R^n)$, it follows easily that
\begin{equation}\label{eqC2C3}
\sum_{P\in \bar \cS_{m_0,v}(Q_0)}\ell(P)^{n-2} \geq c\,C_2\,\ell(Q_0)^{n-2},
\end{equation}
where $Q_0$ is a dyadic cube from $\DD_{\partial H}$ with side length comparable to $1$ and the notation $P\in \bar \cS_{m_0,v}(Q_0)$
means that $P\in \DD_{\partial H,m_0}(Q_0)$ and there exists some $x\in \overline{P}$ such that $N(x,\ell(P))\geq3/2$.

Next we extend $v$ by antisymmetry to a function $\wt v$ that is harmonic in the whole $\R^n$ and vanishes in $\partial H$.
For each $P\in\cS_{m_0,v}(Q_0)$, there exists some $x\in \overline{P}$ such that 
$$\wt N_{\wt v}(x,\ell(P)) \geq N_{\wt v}(x,\ell(P)) = N_v(x,\ell(P))\geq3/2,$$
where the first inequality follows from Lemma \ref{lemfrequencies}. 
Moreover, for any $x\in Q_0$, 
\begin{align*}
\wt N_{\wt v}(x,\ell(Q_0)) &\leq   \frac12\log_{3/2}\frac{\fint_{\partial B(x,3\ell(Q_0)/2)} |\wt v|^2\,d\HH^{n-1}}{\fint_{\partial B(x,\ell(Q_0))} |\wt v|^2\,d\HH^{n-1}}\\
& \lesssim \log_{3/2}\frac{\fint_{\partial B(x,2\ell(Q_0))} |\wt v|^2\,d\HH^{n}}{\fint_{B(x,\ell(Q_0))} |\wt v|^2\,d\HH^{n}}\\
&\lesssim N_{\wt v} (x,2\ell(Q_0)) = \lim_{k\to\infty}N_{u_k} (x,2\ell(Q_0))\lesssim N_2.
\end{align*}
Now Theorem 3.37 from \cite{Naber-Valtorta} ensures that
$$\sum_{P\in \bar \cS_{m_0,\wt v}(Q_0)}\ell(P)^{n-2} \leq C_3\,\ell(Q_0)^{n-2},$$
where the constant $C_3$ above depends only on $n$ and $N_2$, which contradicts \rf{eqC2C3} if we choose $C_2$ such that $cC_2>C_3$.
\end{proof}

Finally, we prove the main result of the section.

\begin{proof}[\bf Proof of Theorem \ref{teoHausdorff}]
Fix \(\alpha>0\), and choose \(\eta,\lambda>0\) so that \(2(\eta+\lambda)<\alpha\).
Denote by $\cS$ the set of singular points from $\Sigma$.
It suffices to prove that, for any cube $R_0\in\DD_\Sigma$, sufficiently small,  with $32R_0\subset \Sigma$, and any $\alpha>0$, 
$$\HH_\infty^{n-2+\alpha}(\cS\cap R_0)=0.$$
To this end, for $m\geq1$, we split
$$R_0 = \bigg(\bigcup_{Q\in\Nice(\lambda,\delta,k,m)} Q \bigg)\cup \bigg(\bigcup_{Q\in\Ug(\lambda,\delta,k,m)} Q\bigg).$$
By Lemma \ref{lem4.2}, choosing $\alpha>2(\eta+\lambda)$ and $k$ large enough as above, we have
\begin{equation}\label{eqsumUG1}
\sum_{Q\in\Ug(\lambda,\delta,k,m)}\ell(Q)^{n-2+\alpha}\leq C_1\,e^{-m}.
\end{equation}
On the other hand, by Lemma \ref{lem4.3} and Lemma \ref{lemCJPP2}, we can assume $m$ large enough so that it holds that 
$$N^*(P) \leq CN_0=:N_2 \quad \mbox{ for every $P\in\DD_\Sigma$ contained in some $Q\in\Nice(\lambda,\delta,k,m).$}$$

Next we will show that, for any $Q\in\Nice(\lambda,\delta,k,m)$,
\begin{equation}\label{eqHH9} 
\HH_\infty^{n-2+\alpha}(\cS\cap Q)=0,
\end{equation}
which implies that
$$\HH_\infty^{n-2+\alpha}\bigg(\bigcup_{Q\in\Nice(\lambda,\delta,k,m)} Q\cap \cS \bigg)=0.$$
Together with \rf{eqsumUG1}, this gives
$$\HH_\infty^{n-2+\alpha}(\cS\cap R_0) \leq C_1e^{-m},$$
and since $m$ is arbitrary, we get $\HH_\infty^{n-2+\alpha}(\cS\cap R_0)=0$.

To prove \rf{eqHH9}, observe first that if $x\in\cS\cap P$ for some $P\in\DD_{\Sigma,j}(Q)$, with $j\geq1$, then $N(x,r)> N(x,0)-1/4 >3/2$ for $0<r\leq \ell(Q)$, by Lemma
\ref{lemNdecreix} applied with with $\ve=1/4$, assuming $Q$ small enough.
Consequently, $P\in\cS_j(Q)$, where $\cS_j(Q)$ is defined as in Lemma \ref{lemNV}.

Next, for any $j\geq1$, denote by $\TT_j(Q)$ the family of cubes $P\in\DD_{\Sigma,j}(Q)$ such that $P\cap\cS\neq\varnothing$,
so that we have
\begin{equation}\label{eqtriv839}
\cS\cap Q\subset \bigcap_{j\geq1}\bigcup_{P\in\TT_{m_0j}(Q)}P,
\end{equation}
where $m_0$ is some large natural number to be chosen below.
From the definition of the families $\TT_{m_0j}(Q)$, it follows that
$$\bigcup_{P\in\TT_{m_0j}(Q)}P = \bigcup_{R\in\TT_{m_0(j-1)}(Q)} \bigcup_{P\in\TT_{m_0}(R)}P.$$
On the other hand, by Lemma \ref{lemNV} and the discussion above, we have
$$\sum_{P\in\TT_{m_0}(R)}\ell(P)^{n-2} \leq \sum_{P\in\TT_{m_0}(R)}\ell(P)^{n-2}\leq C_2\,\ell(R)^{n-2}.$$
Hence,
$$\sum_{P\in\TT_{m_0j}(Q)}\ell(P)^{n-2} \leq C_2\sum_{R\in\TT_{m_0(j-1)}(Q)}\ell(R)^{n-2}.$$
Iterating, we deduce
$$\sum_{P\in\TT_{m_0j}(Q)}\ell(P)^{n-2} \leq C_2^j\ell(Q)^{n-2},$$
which yields
$$\sum_{P\in\TT_{m_0j}(Q)}\ell(P)^{n-2+\alpha} \leq C_2^j\,2^{-m_0j\alpha}\ell(Q)^{n-2+\alpha}.$$
Choosing $m_0$ large enough so that $C_2\,2^{-m_0\alpha}\leq1/2$ (so $m_0$ depends on $\alpha$ and it should be chosen before $m$) and taking into account \rf{eqtriv839}, we obtain
$$\HH_\infty^{n-2+\alpha}(\cS\cap Q) \lesssim \sum_{P\in\TT_{m_0j}(Q)}\ell(P)^{n-2+\alpha} \leq 2^{-j}\ell(Q)^{n-2+\alpha}\to 0 $$
as $j\to\infty$, which proves \rf{eqHH9} and completes the proof of the theorem.
\end{proof}

% ********************************************************************************************
\vv
\bibliographystyle{alpha}  % or alpha, plain, etc.
\bibliography{bibl}

\end{document}